\documentclass{article}

\usepackage[margin=3.4cm]{geometry}

\usepackage[utf8]{inputenc}

\usepackage[dvipsnames]{xcolor}

\usepackage{graphicx} 
\usepackage{amsmath,amsfonts,amssymb, mathtools, amsthm,mathrsfs}
\usepackage{url}
\usepackage[normalem]{ulem}
\usepackage{tikz}
\usetikzlibrary{decorations.pathreplacing,arrows.meta,shapes.misc}

\usepackage[algo2e,vlined,ruled,linesnumbered]{algorithm2e} 
\SetKwIF{If}{ElseIf}{Else}{if}{}{else if}{else}{end if}%
\SetKwFor{While}{while}{}{end while}%
\SetKwFor{For}{for}{}{end for}%
\DontPrintSemicolon

\usepackage{enumitem}

\newcommand{\piv}[1]{\mathrm{low}\left(#1\right)}

\definecolor{OIorange}{HTML}{E69F00}
\definecolor{OIsky}{HTML}{56B4E9}
\definecolor{OIgreen}{HTML}{009E73}
\definecolor{OIblue}{HTML}{0072B2}
\definecolor{OIverm}{HTML}{D55E00}
\definecolor{OIpurple}{HTML}{CC79A7}

\usepackage{adjustbox}

\usepackage{tikz}
\usepackage{tikz-cd}
\usetikzlibrary{arrows}
\usetikzlibrary{arrows.meta}
\usetikzlibrary{patterns}
\usetikzlibrary{decorations.pathreplacing}
\usetikzlibrary{calc}

\usepackage[hidelinks]{hyperref} 
\usepackage[capitalize, nameinlink, noabbrev]{cleveref}
\usepackage{aliascnt}

\theoremstyle{plain} 
\newtheorem{theorem}{Theorem}[section]
\newaliascnt{lemma}{theorem}
\newtheorem{lemma}[lemma]{Lemma}
\aliascntresetthe{lemma}
\newaliascnt{proposition}{theorem}
\newtheorem{proposition}[proposition]{Proposition}
\aliascntresetthe{proposition}
\newaliascnt{corollary}{theorem}
\newtheorem{corollary}[corollary]{Corollary}
\aliascntresetthe{corollary}
\theoremstyle{definition} 
\newaliascnt{definition}{theorem}

\aliascntresetthe{definition}
\newaliascnt{remark}{theorem}
\newtheorem{remark}[remark]{Remark}
\aliascntresetthe{remark}
\newaliascnt{example}{theorem}

\aliascntresetthe{example}

\crefname{theorem}{Theorem}{Theorems}
\Crefname{theorem}{Theorem}{Theorems}
\crefname{lemma}{Lemma}{Lemmas}
\Crefname{lemma}{Lemma}{Lemmas}
\crefname{proposition}{Proposition}{Propositions}
\Crefname{proposition}{Proposition}{Propositions}
\crefname{corollary}{Corollary}{Corollaries}
\Crefname{corollary}{Corollary}{Corollaries}
\crefname{definition}{Definition}{Definitions}
\Crefname{definition}{Definition}{Definitions}
\crefname{remark}{Remark}{Remarks}
\Crefname{remark}{Remark}{Remarks}
\crefname{example}{Example}{Examples}
\Crefname{example}{Example}{Examples}

  

\theoremstyle{plain}

\theoremstyle{remark}
\newtheorem{construction}[theorem]{Construction}

\usepackage{nicematrix}

\newcommand\R{\mathbb{R}}
\newcommand{\Z}{\mathbb{Z}}
\renewcommand\P{\mathbb{P}}

\newcommand{\VR}{\mathrm{VR}}

\newcommand{\diam}[1]{\mathrm{diam}(#1)}

\newcommand{\cost}[1]{\mathrm{cost}(#1)}
\newcommand{\eps}{\varepsilon}

\newcommand{\define}[1]{{\bf \boldmath{#1}}}

\usepackage{xspace}

\title{Realizing the worst-case complexity for barcode reduction of Vietoris--Rips filtrations}

\author{Barbara Giunti\footnote{SUNY at Albany, NY, USA} \and Ethan Wright\footnote{SUNY at Albany, NY, USA, \texttt{ewright2@albany.edu} - corresponding author}}

\date{}

\begin{document}

\maketitle

\maketitle

\begin{abstract}
We present the first (to the best of our knowledge) Vietoris--Rips filtrations realizing the worst-case complexity for the barcode reduction (in dimension 1). 
Previous constructions were restricted to truncated Vietoris--Rips filtrations, or clique filtrations that were not geometrically realized as a Vietoris--Rips filtration, or filtrations with only linearly many edges and triangles. 
We present two constructions: one realizes the worst case for the boundary matrix and the other for the coboundary matrix. 
We also include some theoretical bounds showing that the probability of obtaining a worst-case construction goes to zero as the number of vertices grows.
\end{abstract}

\section{Introduction}\label{sec_intro}

In this paper, we answer in the positive the question: can the worst-case complexity for the barcode reduction algorithm be achieved by a Vietoris--Rips filtration? 
This question is of interest because computing the barcode of a filtration is the most computationally heavy step in the pipeline of (1-parameter) persistent homology, which in turn is motivated by hundreds of applications \cite{donut}. 

While it is possible to compute the barcode in matrix multiplication time \cite{matrix_multi}, the fastest approaches in practice are the ones relying on (a restricted version of) Gaussian elimination \cite{bauer2021ripser,phat_paper,kapulkin2026redzed,koyama2023faster,maria2014gudhi,dionysus,perez2021giotto}. 
These are variants of the standard barcode algorithm \cite{standard_alg}, performing typically only row or only column operations respecting the rank of the \emph{lower-left submatrices} \cite{keepitsparse}. 
Therefore, in practice, the most efficient algorithms for barcode computation have the same worst-case complexity as Gaussian elimination: given a matrix with $R$ rows and $C$ columns, with $R<C$, the worst-case complexity of these algorithms is $\mathcal{O}(R^2C)$. 
However, it has been observed in several instances that this complexity is rarely achieved in practice \cite{bauer2021ripser,phat_paper,roadmap}, and it is also known that it is not obtained on average \cite{giunti_average,giunti_expected}. 

It is therefore natural to ask whether there exist instances realizing such worst-case complexity. 
Indeed, several works have already studied this question. 
In \cite{morozov2005worst-case}, the author constructs a filtration on $n$ vertices with $\mathcal{O}(n)$ edges and triangles whose reduction requires $\mathcal{O}(n^3)$ operations. 
However, the filtration described was an abstract one, i.e., one where the order of the simplices is chosen freely and not constrained by geometric features. 
In \cite{cetin2026}, the authors construct a collection of geometric filtrations that can be realized by Vietoris--Rips filtrations. 
Vietoris--Rips filtrations are among the most used filtrations in practical data analysis \cite{donut} since they are flag (or clique) filtrations constructed from the mutual distances (or, more generally, dissimilarities) between points in a point cloud, and do not require checking triple intersections or other geometrical properties. 
However, the constructions in \cite{cetin2026} are not full filtrations, i.e., they do not contain all possible edges and triangles over the set of vertices, as a full Vietoris--Rips filtration would require, but only linearly many of them. 
In \cite{giunti_average,giunti_expected}, the authors presented an abstract clique filtration realizing the worst-case complexity, but such a filtration cannot be realized geometrically as a Vietoris--Rips filtration in a fixed ambient dimension. 
Therefore, the goal of this paper is to construct a family of Vietoris--Rips filtrations in a fixed ambient dimension over arbitrarily many vertices whose barcode reduction achieves the worst-case complexity (in degree 1). 
To do so, they will also need to achieve the worst-case \define{fill-in}, i.e., become dense. 

We note that, often, since one considers the total (co)boundary matrix of a filtration, $R=C$ and hence the worst-case complexity is \emph{cubic} in the number of rows (=simplices in the filtration). 
For a more refined analysis, one can study the complexity of the $k$-boundary matrix, whose rows are given by $(k-1)$-simplices and columns by the $k$-simplices. 
In the case of a Vietoris--Rips filtration over $n$ vertices, this translates into $\mathcal{O}(n^{k})$-many rows and $\mathcal{O}(n^{k+1})$-many columns, i.e., into a worst-case complexity of $\mathcal{O}(n^{2k}n^{k+1})=\mathcal{O}(n^{3k+1})$. 
We will build two filtrations realizing this worst case for $k=2$: one, presented in \cref{sec_deg1_hom}, for the standard barcode algorithm \cite{standard_alg} in homology, and another (\cref{sec_deg1_cohom}) for the same algorithm in cohomology. 
We also study the case $k=1$ in \cref{sec_deg0}, which can be read as a warm-up for the technical constructions in \cref{sec_deg1_hom,sec_deg1_cohom}. 

Besides the fact that each simplex must enter after its boundaries, one has complete freedom to order simplices as they wish in an abstract simplicial complex. 
On the other hand, for geometric objects such as Vietoris--Rips filtrations, to have freedom to choose the ordering of a group of simplices, we need them to appear at the same scale value. 
In degree $1$, this will require a large collection of edges that all have the same length (see \cref{fig_vr_1hom_2unitcircles}). 
Placing the points so that a sufficiently large number of edges and triangles enter at the same time is one of the challenges of the worst-case constructions.

Moreover, in \cref{sec_bounds}, we show that, for any $k>1$, the probability of obtaining worst-case constructions for the Vietoris--Rips (and \v{C}ech) filtrations goes to zero as the number of vertices grows for point clouds randomly sampled in the unit (hyper)cube. 
For completeness, since these last two results are consequences of the ones presented in \cite{giunti_expected}, we also add similar bounds for the Erd\H{o}s--R\'enyi filtrations for $k=1$ in \cref{sec_er_bounds}, which, however, will not be discussed elsewhere in the paper. 
\medskip

\begin{figure}[h]
\centering
\tikzset{
  ent/.style={circle,fill=black,inner sep=0pt,minimum size=5pt},
  fil/.style={cross out,draw=OIblue,line width=1.3pt,inner sep=0pt,minimum size=6pt},
  piv/.style={draw=OIverm,line width=1.1pt,inner sep=0pt,minimum size=10pt},
  lnk/.style={line width=3pt,line cap=round},
  call/.style={font=\large,align=center},
  side/.style={font=\large,text width=3.0cm},
  arr/.style={-{Stealth[length=5pt]},line width=0.7pt,black!75},
  brc/.style={decorate,decoration={brace,amplitude=4pt},line width=0.6pt}}
\resizebox{1\textwidth}{!}{%
\begin{tikzpicture}[x=0.42cm,y=0.42cm]
\begin{scope}[shift={(0,0)}]
  \fill[OIsky!30] (0,0) rectangle (5,-16);
  \fill[OIorange!30] (5,0) rectangle (10,-16);
  \fill[OIpurple!35] (10,0) rectangle (13,-16);
  \draw[black!45] (0,-5) -- (13,-5);
  \draw[black!45] (0,-10) -- (13,-10);
  \draw[black!45] (5,0) -- (5,-16);
  \draw[black!45] (10,0) -- (10,-16);
  \draw[black!70] (0,0) rectangle (13,-16);
  \draw[lnk,OIblue!75] (0.5,-10.5) -- (0.5,-11.5);
  \draw[lnk,OIblue!75] (1.5,-11.5) -- (1.5,-12.5);
  \draw[lnk,OIblue!75] (2.5,-12.5) -- (2.5,-13.5);
  \draw[lnk,OIblue!75] (3.5,-13.5) -- (3.5,-14.5);
  \draw[lnk,OIblue!75] (4.5,-14.5) -- (4.5,-15.5);
  \foreach \c/\r in {0/11, 0/2, 0/10, 1/11, 1/4, 1/12, 2/0, 2/12, 2/13, 3/3, 3/13, 3/14, 4/1, 4/14, 4/15, 5/9, 5/15, 6/8, 6/10, 7/15, 7/7, 8/11, 8/6, 9/5, 9/15, 10/9, 10/5, 11/8, 11/5, 12/9, 12/6} \node[ent] at (\c+0.5,-\r-0.5) {};
  \foreach \c/\r in {0/11, 1/12, 2/13, 3/14, 4/15, 5/15, 6/10, 7/15, 8/11, 9/15, 10/9, 11/8, 12/9} \node[piv] at (\c+0.5,-\r-0.5) {};
  \node[font=\large,align=center,anchor=south,inner sep=2pt] at (2.5,0.15) {first\\cascade};
  \node[font=\large,align=center,anchor=south,inner sep=2pt] at (7.5,0.15) {dense\\cascade};
  \node[font=\large,align=center,anchor=south,inner sep=2pt] at (11.5,0.15) {costly};
  \node[font=\Large,anchor=south] at (6.5,3.0) {(a) Before the reduction};
\end{scope}
\begin{scope}[shift={(17,0)}]
  \fill[OIsky!30] (0,0) rectangle (5,-16);
  \fill[OIorange!30] (5,0) rectangle (10,-16);
  \fill[OIpurple!35] (10,0) rectangle (13,-16);
  \draw[black!45] (0,-5) -- (13,-5);
  \draw[black!45] (0,-10) -- (13,-10);
  \draw[black!45] (5,0) -- (5,-16);
  \draw[black!45] (10,0) -- (10,-16);
  \draw[black!70] (0,0) rectangle (13,-16);
  \draw[lnk,OIblue!75] (0.5,-10.5) -- (0.5,-11.5);
  \draw[lnk,OIblue!75] (1.5,-11.5) -- (1.5,-12.5);
  \draw[lnk,OIblue!75] (2.5,-12.5) -- (2.5,-13.5);
  \draw[lnk,OIblue!75] (3.5,-13.5) -- (3.5,-14.5);
  \draw[lnk,OIblue!75] (4.5,-14.5) -- (4.5,-15.5);
  \draw[lnk,OIorange!85!black] (5.5,-9.5) -- (5.5,-10.5);
  \draw[lnk,OIorange!85!black] (6.5,-8.5) -- (6.5,-9.5);
  \draw[lnk,OIorange!85!black] (7.5,-7.5) -- (7.5,-8.5);
  \draw[lnk,OIorange!85!black] (8.5,-6.5) -- (8.5,-7.5);
  \draw[lnk,OIorange!85!black] (9.5,-5.5) -- (9.5,-6.5);
  \foreach \c/\r in {0/11, 0/2, 0/10, 1/11, 1/4, 1/12, 2/0, 2/12, 2/13, 3/3, 3/13, 3/14, 4/1, 4/14, 4/15, 5/9, 6/8, 7/7, 8/6, 9/5, 10/9, 10/5, 11/8, 11/5, 12/9, 12/6} \node[ent] at (\c+0.5,-\r-0.5) {};
  \foreach \c/\r in {5/0, 5/1, 5/2, 5/3, 5/4, 5/10, 6/0, 6/1, 6/2, 6/3, 6/4, 6/9, 7/0, 7/1, 7/2, 7/3, 7/4, 7/8, 8/0, 8/1, 8/3, 8/4, 8/7, 9/0, 9/1, 9/3, 9/4, 9/6} \node[fil] at (\c+0.5,-\r-0.5) {};
  \foreach \c/\r in {0/11, 1/12, 2/13, 3/14, 4/15, 5/10, 6/9, 7/8, 8/7, 9/6, 10/9, 11/8, 12/9} \node[piv] at (\c+0.5,-\r-0.5) {};
  \node[font=\large,align=center,anchor=south,inner sep=2pt] at (2.5,0.15) {first\\cascade};
  \node[font=\large,align=center,anchor=south,inner sep=2pt] at (7.5,0.15) {dense\\cascade};
  \node[font=\large,align=center,anchor=south,inner sep=2pt] at (11.5,0.15) {costly};
  \node[font=\Large,anchor=south] at (6.5,3.0) {(b) During the reduction};
\end{scope}
\draw[brc] (-0.3,-4.9) -- (-0.3,-0.1) node[midway,left=5pt,side,align=right] {unique\\non-zero entries};
\draw[brc] (-0.3,-15.9) -- (-0.3,-10.1) node[midway,left=5pt,side,align=right] {cascade};
\node[call,anchor=north] at (7.5,-16.4) {pivots fall on the cascade};
\draw[brc] (30.3,-0.1) -- (30.3,-4.9) node[midway,right=5pt,side,align=left] {fill-in:\\dense columns};
\draw[brc] (30.3,-5.1) -- (30.3,-9.9) node[midway,right=5pt,side,align=left] {dense\\cascade};
\draw[OIgreen,line width=1.5pt,-{Stealth[length=5pt]}] (27.5,-9.5) -- (23.5,-9.5) -- (23.5,-8.5) -- (24.5,-8.5) -- (24.5,-7.5) -- (25.5,-7.5) -- (25.5,-6.5) -- (26.5,-6.5);
\draw[brc,OIgreen] (27,-16.3) -- (23,-16.3) node[midway,below=4pt,call,text=black] {many additions of dense columns};
\node[font=\large,anchor=north] at (15.0,-18.4) {\tikz[baseline={([yshift=-0.55ex]current bounding box.center)}]\node[ent,anchor=center]{}; non-zero entry\quad\ \tikz[baseline={([yshift=-0.55ex]current bounding box.center)}]\node[fil,anchor=center]{}; fill-in\quad\ \tikz[baseline={([yshift=-0.55ex]current bounding box.center)}]{\node[ent,anchor=center]{};\node[piv,anchor=center]{};} pivot\quad\ \tikz[baseline={([yshift=-0.55ex]current bounding box.center)}]\draw[OIgreen,line width=1.5pt,-{Stealth[length=5pt]}] (0,0) -- (1.8,0); Path of the pivot of a costly column};
\end{tikzpicture}}
\caption{Pictorial example of the main construction of the paper. 
(a)~A boundary matrix with a first cascade of columns with unique non-zero entries, a group of columns whose pivots fall on it, and a group of costly columns.
(b)~Passing through the first cascade fills the middle columns, which then form a second, dense cascade; every costly column must walk along it, and is thus added to many dense columns. For cohomology the same idea is applied to the rows.}
\label{fig_intro}
\end{figure}
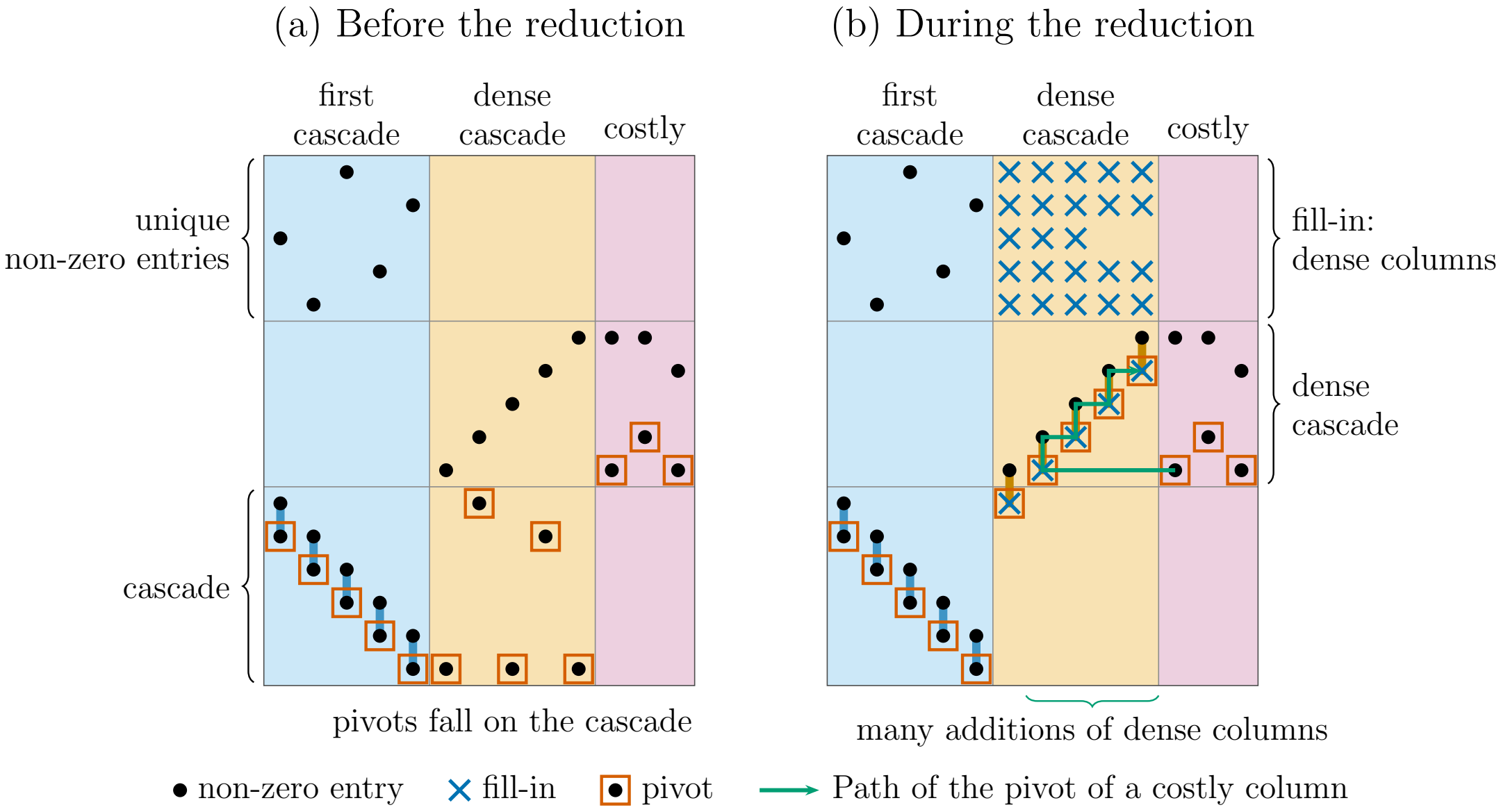

\textbf{Proof idea.}
Since the filtrations presented in \cref{sec_deg1_hom,sec_deg1_cohom} are rather technical, we now present their high-level intuition, referring to \cref{fig_intro} for an illustration of the idea. 
The key notion is that of a \define{cascade}: a collection of columns of a matrix $M$ such that, whenever a column outside the collection must be added to a column within the collection during the reduction of $M$, the external column must also be added to ``the rest'' of the columns in the collection, in some sense.
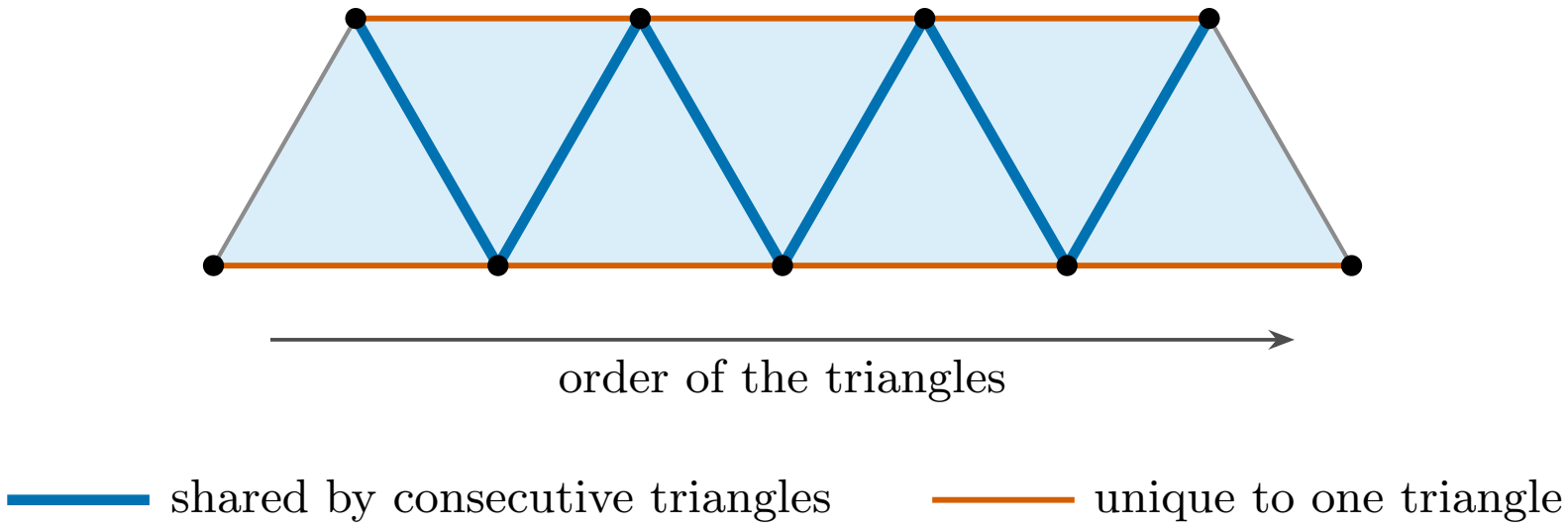
\begin{figure}[h]
\centering
\begin{tikzpicture}[x=1.9cm,y=1.65cm,
  vtx/.style={circle,fill=black,inner sep=0pt,minimum size=4pt},
  shared/.style={OIblue,line width=2pt},
  own/.style={OIverm,line width=1.1pt},
  other/.style={black!45,line width=0.8pt},
  tri/.style={fill=OIsky!22,draw=none}]
  \foreach \j in {0,...,3} \fill[tri] (\j,0) -- (\j+1,0) -- (\j+0.5,1) -- cycle;
  \foreach \j in {1,...,3} \fill[tri] (\j,0) -- (\j-0.5,1) -- (\j+0.5,1) -- cycle;
  \foreach \j in {0,...,3} \draw[own] (\j,0) -- (\j+1,0);
  \foreach \j in {1,...,3} \draw[own] (\j-0.5,1) -- (\j+0.5,1);
  \foreach \j in {1,...,3} {
    \draw[shared] (\j,0) -- (\j-0.5,1);
    \draw[shared] (\j,0) -- (\j+0.5,1);
  }
  \draw[other] (0,0) -- (0.5,1);
  \draw[other] (4,0) -- (3.5,1);
  \foreach \j in {0,...,4} \node[vtx] at (\j,0) {};
  \foreach \j in {0,...,3} \node[vtx] at (\j+0.5,1) {};
  \draw[-{Stealth[length=5pt]},line width=0.7pt,black!70] (0.2,-0.3) -- (3.8,-0.3)
    node[midway,below,font=\small,black] {order of the triangles};
  \node[font=\small] at (2,-0.95) {%
    \tikz[baseline=-0.6ex]\draw[shared] (0,0) -- (0.5,0); shared by consecutive triangles\qquad
    \tikz[baseline=-0.6ex]\draw[own] (0,0) -- (0.5,0); unique to one triangle};
\end{tikzpicture}
\caption{A cascade of triangles: consecutive triangles share an edge, and each triangle also has a non-shared edge. In the boundary matrix, the shared edges (cascade edges) create the staircase of the cascade, and their non-shared edges (label edges) are the unique non-zero entries (see \cref{fig_intro}).}
\label{fig_cascade_band}
\end{figure}

To obtain a cascade with triangles, we need a collection of them ordered such that each triangle shares one edge with the one that precedes it, and one with the one that follows it, as depicted in \cref{fig_cascade_band}. 
We will call such shared edges \define{cascade} edges, and the edge of a triangle that is not shared with other triangles in the cascade a \define{label} edge.
The most technical part of the proof is not the construction of such a cascade: rather, it is ensuring that their label edges are unique. 
After that, we need a second cascade that gets dense: these are columns that do not start off as a cascade, but rather they become one after having passed through the first cascade. 
By the uniqueness of the label edges, while this second group of columns is reduced passing through the first cascade, it collects numerous non-zero elements, hence this second cascade is \emph{dense}. 
Finally, a last group of columns needs to be constructed so that a considerable portion of them must pass through the second, dense cascade to be reduced, finally realizing the worst-case complexity.

\section{Preliminaries}\label{sec_prelims}

Given a finite set $X$, a \define{simplicial complex} $K$ over $X$ is a collection of subsets of $X$ (called \define{simplices}) such that if $\sigma \in K$ and $\tau \subseteq \sigma$, then $\tau \in K$. 
If some simplex $\sigma$ consists of $k+1$ elements, the \define{dimension} of $\sigma$ is $k$, and we call $\sigma$ a $k$-simplex. 
In this work, we will most often be discussing 0-, 1-, and 2-simplices, i.e., \define{vertices}, \define{edges}, and \define{triangles}, respectively. 
For a $(k+1)$-simplex $\sigma \in K$, we define the \define{boundary} of $\sigma$ to be the set of subsets of cardinality $k+1$ of $\sigma$, i.e., its subsimplices of dimension $k$. 
Any subset $L \subseteq K$ of a simplicial complex $K$ which is itself a simplicial complex is a \define{subcomplex} of $K$.
A nested sequence of simplicial complexes $K_{t_1} \subseteq K_{t_2} \subseteq \dots \subseteq K_{t_n} = K$ is called a \define{filtration} (or \define{filtered simplicial complex}) over $K$. 
Each simplex $\sigma$ in a filtration has an \define{entrance time}, given by the smallest $t_i$ such that $\sigma$ is in the filtration. 
Assigning a total order to the simplices of a filtration, one can write its \define{(total) boundary matrix}, where each column and row represents a simplex, and the column of simplex $\tau$ has a $1$ in each row of simplex $\sigma$ such that $\sigma$ is in the boundary of $\tau$, and $0$ otherwise. 
The $k$-dimensional \define{boundary matrix} of a filtration with $R$ $(k-1)$-simplices and $C$ $k$-simplices is the $(R \times C)$ matrix obtained by restricting the total boundary matrix to the $(k-1)$-simplices on the rows and $k$-simplices on the columns.
Throughout this work, we will assume that the total order chosen is a refinement of the partial order given by the entrance times. 
However, we allow for multiple simplices to share the same entrance time, breaking the ties with carefully picked choices to ensure the worst-case complexity. 
\medskip

Let $X=\{x_0,\dots,x_n\}$ be a finite set of points in $\mathbb{R}^d$. 
The \define{Vietoris--Rips complex at radius $t$} on $X$ is given by:
\begin{equation}
    VR(X)_t \coloneqq \{\sigma \subseteq X \ \vert \ \mathrm{dist}(x_i,x_j)\leq t \ \text{ for all } x_i,x_j \in \sigma\}
\end{equation}
where $\mathrm{dist}$ is the Euclidean distance in $\mathbb{R}^d$.
The \define{Vietoris--Rips filtration over $X$} is the nested sequence of simplicial complexes $VR(X) \coloneqq VR_0(X) \subseteq \cdots \subseteq VR_\diam{X}$. 
The \textbf{\v{C}ech complex at scale} $\alpha$, $\check{C}_\alpha(X)$, is the simplicial complex whose simplices are those $\sigma$ such that $\cap_{x_i \in \sigma} B_\alpha(x_i) \ne \emptyset$. 
A simplex $\sigma$ is in $\check{C}_\alpha(X)$ exactly when the radius of the smallest ball containing all the vertices of $\sigma$, the so-called minimal enclosing ball (MEB), is less than or equal to $\alpha$. 
Letting the scale $\alpha$ range from 0 to the smallest $\alpha_M$ such that $\check{C}_{\alpha_M}(X)$ contains all possible simplices, we obtain the \textbf{\v{C}ech filtration} $\check{C}(X)$.
\medskip 

Let $M$ be an $(R \times C)$-matrix over $\Z_2$. 
Let the columns of $M$ be $M_1, \dots, M_C$, and for a non-zero column $M_i$, let its \define{pivot} be the row index of its lowest non-zero entry, denoted \define{$\piv{M_i}$}. 
The symbol $\# M_i$ denotes the number of non-zero entries in the column, and $\# M=\sum_{i=1}^{C} \# M_i$ is the total number of non-zero entries in the matrix.
The process of performing left-to-right column additions until all pivots are unique, as described in \cref{algorithm_std_red}, is called \define{matrix reduction}. 
While at column $i$, we perform a left-to-right column addition exactly when its pivot is shared by an earlier column $j$ ($j<i$). 
Once all pivots are unique, the matrix is \define{reduced}.
The \define{cost} of a column addition $M_i \leftarrow M_i + M_j$ is given by $\# M_j$. 
We call the added cost of all column additions performed during the reduction of a matrix $M$ the \define{cost of matrix reduction}, denoted $\cost{M}$. The \define{fill-in} of a reduced matrix $M'$ is $\# M'$. 
It is clear that for any $(R \times C)$-matrix $M$, $\# M < RC$. 

\begin{algorithm2e}[h]
	\caption{\sc{Standard Barcode Algorithm} \cite{standard_alg}}
	\label{algorithm_std_red}
	\KwIn{Boundary matrix $D$ with $C$ columns \hfill \textbf{Output: }Reduced matrix $D'$}
	$D' = D$ \;
	\For{$j = 1,\dots,C$}{ 
		\While{$\piv{D'[j']}=\piv{D'[j]}\neq 0$ for $j' < j$}{
			add $D'[j']$ to $D'[j]$}
	} 
\end{algorithm2e}

\section{Degree 0}\label{sec_deg0}

In the probabilistic results of \cref{sec_bounds}, the case where $k=1$, i.e., the $1$-boundary matrix from edges to vertices, was not examined.
It is well known that the computation of the $0$-barcode reduces to finding a minimum spanning tree on the edges whose weight is given by their filtration value. 
Therefore, 0-persistence is usually computed via a union-find algorithm, which runs in $\mathcal{O}(n^2 \alpha (n^2))$, where $\alpha$ is the slow-growing inverse Ackermann function \cite[Section~3.5.3] {dey_wang}, instead of matrix reduction.
Nevertheless, it is quite useful to study the behavior of the $1$-boundary matrix during the standard reduction, firstly because, by the nature of the filtration, its worst-case reduction is much lower than the general one (\cref{th_deg0_bound}), and secondly because the construction we present realizing this worst case is much simpler but contains all the key ideas of the one we present in \cref{sec_deg1_hom,sec_deg1_cohom}, 
and thus can be used as a training ground for understanding those proofs.

We remark that the results of \cref{th_deg0_bound} and \cref{deg0_worst_contrstruction_general} hold for any simplicial complex with $\Theta(n)$ vertices and $\Theta(n^2)$ edges, and do not depend on properties of Vietoris--Rips or \v{C}ech filtrations. 
\medskip

Given a filtration over $n$ vertices with $\Theta(n^2)$ edges, its $1$-boundary matrix has $r=n$ rows and $c=\Theta(n^2)$ columns. 
Hence, its worst-case fill-in and complexity from the general case of Gaussian elimination are $\mathcal{O}(n^2)$ and $\mathcal{O}(n^4)$, respectively. 
We now show that these worst-case estimates can be lowered by one order of magnitude. 

\begin{theorem}\label{th_deg0_bound}
    Let $X$ be a simplicial complex over $n$ vertices with $\Theta(n^2)$ edges, and $D$ its 1-boundary matrix.
    If $D'$ is the reduced 1-boundary matrix, then $\# D' = \mathcal{O}(n)$ and $\cost{D} = \mathcal{O}(n^3)$.
\end{theorem}

\begin{proof}
    Let $D_r$ denote the $r$-th column of the 1-boundary matrix of $X$. We prove via (strong) induction on $r$ that at any point during the reduction of $D_r$, the number of ones it has is 0 or 2.
    This is trivially true for $D_1$, by definition of the boundary matrix.
    Now, assume that for all $1 \le j < r$, $D_j$ has 0 or 2 ones and $D_j$ is reduced. If $D_j$ and $D_r$ share a pivot, $\#D_j = 2$ and we have two cases:
    \begin{enumerate}
        \item If the non-pivot entry of $D_j$ is in the same row as $D_r$, the addition $D_j+D_r \to D_r$ results in $\#D_r=0$ and $D_r$ is fully reduced.
        \item If the non-pivot entry of $D_j$ is in a different row from $D_r$, then the pivot is flipped to zero, and another one is added. This results in $\#D_r=2$, and we now reduce this updated column.
    \end{enumerate}

    Thus, during the reduction of $\binom{n}{2} = \mathcal{O}(n^2)$ columns, we add up to $n$ columns to each, performing a maximum of 2 bitflips each time. Thus, $\cost{D} = \mathcal{O}(n^3)$. 
    After reduction, pivot indices must be unique, of which there are $\mathcal{O}(n)$ options. 
    Then, at most, $\mathcal{O}(n)$ columns will be non-zero, each of which has at most two non-zero entries. 
    The fill-in bound follows.
\end{proof}

Now that we have more refined worst-case bounds for degree 0, we turn to the question of its realizability. 
In the rest of the section, we answer in the positive with two constructions. 
We present an abstract filtered chain complex realizing the worst cases of \cref{th_deg0_bound} in \cref{deg0_worst_contrstruction_general}, and we show it can be realized by a Vietoris--Rips complex in \cref{deg0_worst_contrstruction_vr}.

Two major components will be needed for such a construction. 
Firstly, we need a collection of $\mathcal{O}(n)$ edges such that each endpoint of an edge is shared by exactly one other edge in the collection (besides the first and last, which need only share one of their endpoints). 
In the proof of \cref{deg0_worst_contrstruction_general}, they are called Group 1.
Secondly, we need a larger collection of $\mathcal{O}(n^2)$ edges sharing endpoints with a ``large'' enough portion of the first collection, so that reduction forces many column additions. 
These will be called Group~$2$.

\begin{proposition}\label{deg0_worst_contrstruction_general}
    For every $n$, there exists a simplicial complex over $n$ vertices for which the left-to-right reduction of the 1-boundary matrix has a fill-in of $\Theta(n)$ and a cost of $\Theta(n^3)$.
\end{proposition}

\begin{figure}[ht]
\centering
\begin{tikzpicture}[
    v/.style={circle, fill, inner sep=1.3pt},
    g1/.style={very thick, blue!70!black},
    g2/.style={gray!55},
    walk/.style={-{Stealth[length=4pt]}, red!70!black, thick, bend right=40}
  ]
  \foreach \i in {1,...,5} {
    \node[v, label={[yshift=9pt]above:$a_{\i}$}] (a\i) at (1.8*\i, 2.4) {};
    \node[v, label=below:$b_{\i}$] (b\i) at (1.8*\i, 0) {};
  }
  \foreach \i in {1,...,5} \foreach \j in {1,...,5} \draw[g2] (a\i)--(b\j);
  \draw[red!70!black, very thick] (a4)--(b3);
  \foreach \i/\j in {1/2,2/3,3/4,4/5} \draw[g1] (a\i)--(a\j);
  \foreach \i in {1,...,5} { \node[v] at (a\i) {}; \node[v] at (b\i) {}; }
  \draw[walk] (a4) to node[above, font=\scriptsize] {$+\,a_3a_4$} (a3);
  \draw[walk] (a3) to node[above, font=\scriptsize] {$+\,a_2a_3$} (a2);
  \draw[walk] (a2) to node[above, font=\scriptsize] {$+\,a_1a_2$} (a1);
  \node[blue!70!black, font=\small] at (10.6,2.4) {Group 1};
  \node[gray!70!black, font=\small] at (10.6,1.2) {Group~$2$};
\end{tikzpicture}
\caption{Example construction for $n=5$. 
Group 1 is the path $a_1a_2\cdots a_n$ (blue) and Group~$2$ is the complete bipartite graph between $A$ and $B$ (gray). Using the vertex order $b_1<\dots<b_n<a_1<\dots<a_n$, the column of $a_ib_j$ has pivot $a_i$. 
Reducing it adds $a_{i-1}a_i$, then $a_{i-2}a_{i-1}$, and so on, so the pivot walks down the path to $a_1$ (shown for $a_4b_3$ in red). 
Each of the $n^2$ Group~$2$ columns therefore triggers $\Theta(n)$ column additions in Group 1.}
\label{fig_deg0_general}
\end{figure}
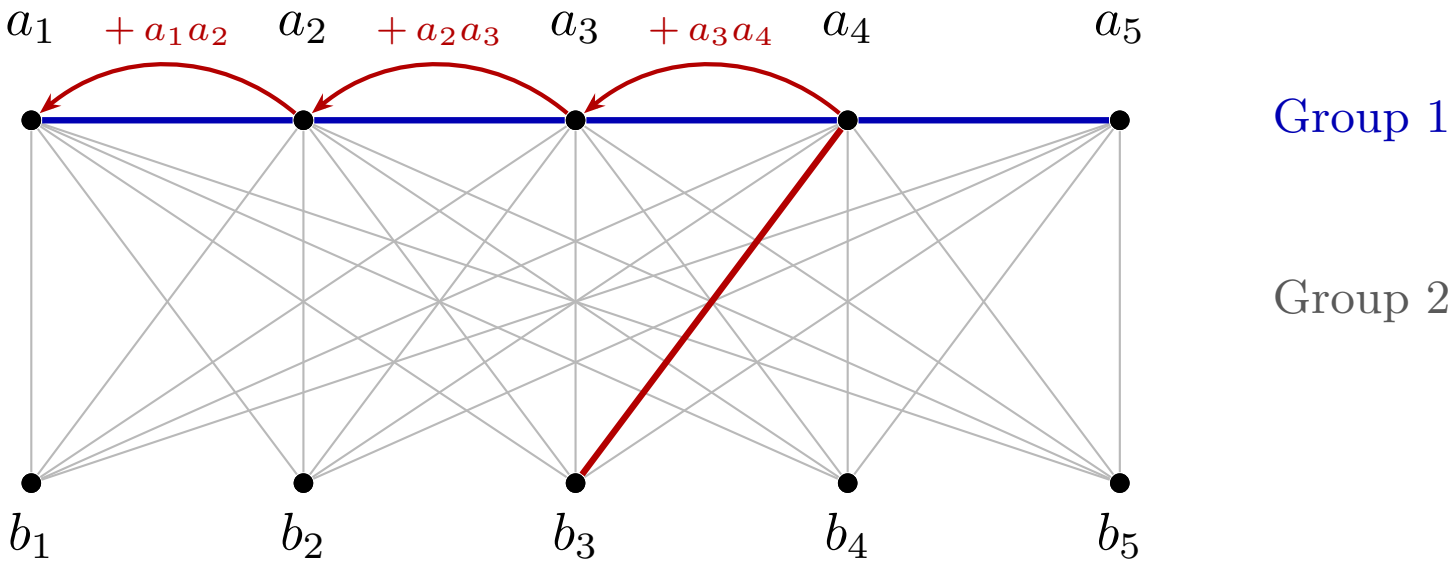

\begin{proof}
We use a simplicial complex on $2n = \mathcal{O}(n)$ vertices to achieve the desired cost. 
See \cref{fig_deg0_general} for a graphical intuition.
Let $a_1,\dots,a_n$ and $b_1,\dots,b_n$ be two groups of $n$ vertices each. 
We fix the ordering $b_1,\dots,b_n, a_1,\dots,a_n$ on the vertices. 
Group 1 edges will be $a_1a_2,a_2a_3,\dots,a_{n-1}a_n$ in that order. 
Group~$2$ edges consist, for each $n \ge i \ge 1$, of the edges $a_ib_1, a_ib_2, \dots, a_ib_n$, with $i$ decreasing from $n$ to 1. 
Note that Group~$2$ edges form a complete bipartite graph between the vertices of $A$ and $B$, so there are $n^2$ edges in this group. 
When a column $c$ in Group 1 is added to column $c'$ in Group 2, the pivot of $c'$ will move up by one, thus getting the same value as the one of the column preceding $c$ in Group 1. 
This continues until all columns before $c$ are added to the Group~$2$ column. 
Thus, the $\mathcal{O}(n^2)$ Group 1 columns must have the $\mathcal{O}(n)$ columns of Group 1 added to them, each of which has two non-zero entries. 
The cost bound follows. 
Each of the edges in Group 1 has a unique pivot, so $\# D' = \mathcal{O}(n)$.
\end{proof}

Now that we know the bounds are tight, we turn to the question of whether or not this could be encountered in practice, i.e., with a Vietoris--Rips or \v{C}ech complex. 
As shown in \cref{deg0_worst_contrstruction_vr}, a similar construction can be realized with a Vietoris--Rips filtration. 
The construction is in $\R$, which means it can be realized in any ambient dimension.

\begin{proposition}\label{deg0_worst_contrstruction_vr}
    For every $n$, there exists a Vietoris--Rips filtration over $n$ vertices in $\R$ for which the left-to-right reduction of the 1-boundary matrix has a fill-in of $\mathcal{O}(n)$ and a cost of $\mathcal{O}(n^3)$.
\end{proposition}

\begin{proof}
    Let $A=\{a_i\}$ where $a_i = -n+i $ for $ i = 1, \dots, n$ and let $B=\{b_i\}$ where $b_i = n-1+i$ for $ i = 1, \dots, n$. 
    Since the order of the vertices in a Vietoris--Rips filtration is chosen arbitrarily, we fix it so that all $B$ vertices come before all $A$ vertices, ordering by increasing index within each group. 
    Moreover, since again the simplices with the same filtration value and degree are ordered arbitrarily, at scale value 1, we fix the ordering 
    \[
    a_1a_2,a_2a_3,\dots,a_{n-1}a_n, b_1b_2,b_2b_3,\dots,b_{n-1}b_n
    \] 
    on the edges since all of these have a birth time of 1.
    
    Let $K_A$ and $K_B$ denote the complete graphs on the subsets $A=\{a_1, \dots, a_n\}$ and $B = \{b_1, \dots, b_n\}$, respectively. 
    Since $\diam{K_A}=\diam{K_B}=n-1$, we have that 
    $K_A, K_B \subset \VR_{n-1}(X)$.
    In particular, the complete graphs $K_A$ and $K_B$ appear before any edges of the complete bipartite graph $K_{A,B}$ since the first edges of $K_{A,B}$ appear at time $n$. 
    Thus, the reduction of columns representing edges in $K_A$ and $K_B$ happens before the reduction of any edges in $K_{A,B}$.

    Now, consider some edge $a_ia_j \in K_A$ with $i<j$ that first appears in $\VR_{1+\eps}(X)$. 
    Then $a_ia_j$ shares a pivot with $a_{j-1}a_j$, and thus we add the latter's column to the former's. 
    This, however, triggers further additions, similarly to what happened in \cref{deg0_worst_contrstruction_general}.
    In this process, we end up adding the columns representing $a_ia_k$ for all the values $\{j-1, j-2, \dots, i+1\}$ in that order, the last of which must result in a zero column.
    Thus, all edges of the form $a_ia_j$ and $b_ib_j$ with $i<j$ and $j \ne i+1$ reduce to zero columns.

    As for the edges in $K_{A,B}$ that appear at the same distance, we fix an order that is decreasing in the index of $a_i$. 
    For example, for the edges that appear at scale $n+3$, we fix the ordering $a_nb_4, a_{n-1}b_3, a_{n-2}b_2, a_{n-3}b_1$.
    When reducing the column for edge $a_nb_1$, we first add the column corresponding to $a_{n-1}a_n$, which moves the pivot of $a_nb_1$ up one. This continues, causing every column corresponding to the edges $a_1a_2,a_2a_3,\dots,a_{n-1}a_n$ to be added as well. 
    This terminates with the pivot for $a_nb_1$ ending up in the row of $a_1$. 
    Any subsequent column with a pivot in $A$, say $a_ib_j$, must then at least be added to all the columns with a pivot in the row of $a_m$ for all $m \le i$. 
    Such columns must then be added to columns with pivots in $B$ rows, and since every unique pivot in the $B$ rows has already been used by a previous column, they will become zero columns during reduction. This observation ensures that future columns will be unaffected by what remains within this group after reduction. All of this guarantees that for all edges $a_ib_j$ where $i=\frac{n}{2}, \dots, n$, of which there are $\left(\frac{n}{2}\right)n = \mathcal{O}(n^2)$, at least $\frac{n}{2} = \mathcal{O}(n)$ column additions are performed. Thus, we have a cost of $\mathcal{O}(n^3).$
\end{proof}

\begin{corollary}\label{deg0_worst_contrstruction_cech}
    For every $n$, there exists a \v{C}ech filtration over $n$ vertices in $\R$ for which the left-to-right reduction of the 1-boundary matrix has a fill-in of $\mathcal{O}(n)$ and a cost of $\mathcal{O}(n^3)$.
\end{corollary}

\begin{proof}
    By halving all the scale values in the proof of \cref{deg0_worst_contrstruction_vr}, it can be shown that the worst cases can be realized with a \v{C}ech complex.
\end{proof}

We recall the definition of \define{a filtration in good order}: every interval in its persistence barcode with zero length corresponds to a pair of simplices $(\sigma, \tau)$ where $\sigma$ is the youngest simplex in the boundary of $\tau$ and $\tau$ is the oldest simplex whose boundary contains $\sigma$. 
Note that since edges in a Vietoris--Rips or \v{C}ech filtration appear at a non-zero scale, every total order on vertices and edges is a good order.

\section{Degree 1 in homology}\label{sec_deg1_hom}

In this section, we pursue a Vietoris--Rips construction whose 2-boundary matrix barcode reduction (using the standard barcode algorithm) results in a worst-case cost and thus computational complexity. 
Recall that in this matrix, the columns represent the $\binom{n}{3}=\Theta(n^3)$ possible triangles in the complex, and the rows represent the $\binom{n}{2} = \Theta(n^2)$ edges. 
Thus, the cost we are hoping to achieve is $\Theta(n^7)$.

As outlined in \cref{sec_intro}, the proof strategy is to first construct a way to enumerate edges that will allow us to order the triangles so that they have a collection of edges forming unique labels and another that will form a cascade. 
We take care of this step in \cref{lem:path} and \cref{all_edges_in_EB_unique}. 
We then construct these edges and triangles as geometric objects in \cref{vr_1hom_worstcase}. 

\begin{lemma}\label{lem:path}
    Fix a prime $p>2n$. 
    Let $A=\{a_i\}_{i=1}^{n}$ and $B=\{b_j\}_{j=1}^{p}$ be two sets.
    Consider the graph $G=(V,E)$ given by $V=\{a_ib_j \,  | \, i=1,\dots,n, \, j=1,\dots,p\}$ and
    \begin{align*}
        E&=\{(a_ib_j,a_{i'}b_{j'})\, | \, i=i' \text{ or } j=j', \text{ for } i=1,\dots,n, \, j=1,\dots,p\}
    \end{align*}
    Then there exists a Hamiltonian path over $G$.
\end{lemma}

\begin{figure}[ht]
\centering
\begin{tikzpicture}[
    cell/.style={draw, minimum size=0.7cm, inner sep=0pt, font=\small},
    mv/.style={-, red!70!black, thick},
    hm/.style={-, blue!60!black, thick},
    lab/.style={font=\scriptsize, blue!60!black, fill=white, inner sep=1pt}
  ]
  \node[cell] (c11) at (1.1,-2.6) {1};
  \node[cell] (c12) at (3.2,-2.6) {2};
  \node[cell] (c13) at (5.3000000000000003,-2.6) {3};
  \node[cell] (c14) at (7.4,-2.6) {4};
  \node[cell] (c15) at (9.5,-2.6) {5};
  \node[cell] (c16) at (11.6000000000000005,-2.6) {6};
  \node[cell] (c17) at (13.700000000000001,-2.6) {7};
  \node[cell] (c21) at (1.1,-5.2) {12};
  \node[cell] (c22) at (3.2,-5.2) {9};
  \node[cell] (c23) at (5.3000000000000003,-5.2) {13};
  \node[cell] (c24) at (7.4,-5.2) {10};
  \node[cell] (c25) at (9.5,-5.2) {14};
  \node[cell] (c26) at (11.6000000000000005,-5.2) {11};
  \node[cell] (c27) at (13.700000000000001,-5.2) {8};
  \node[cell] (c31) at (1.1,-7.800000000000001) {16};
  \node[cell] (c32) at (3.2,-7.800000000000001) {21};
  \node[cell] (c33) at (5.3000000000000003,-7.800000000000001) {19};
  \node[cell] (c34) at (7.4,-7.800000000000001) {17};
  \node[cell] (c35) at (9.5,-7.800000000000001) {15};
  \node[cell] (c36) at (11.6000000000000005,-7.800000000000001) {20};
  \node[cell] (c37) at (13.700000000000001,-7.800000000000001) {18};
  \foreach \j in {1,...,7} \node[font=\small] at (1.1*\j+\j-1,-1.75) {$b_{\j}$};
  \foreach \i in {1,2,3} \node[font=\small, anchor=east] at (0.55,-2.6*\i) {$a_{\i}$};
  \draw[hm] (c11.south) to[bend right=60] node[lab, midway] {$(a_1b_1,a_1b_2)$} (c12.south);
  \draw[hm] (c12.south) to[bend right=60] node[lab, midway] {$(a_1b_2,a_1b_3)$} (c13.south);
  \draw[hm] (c13.south) to[bend right=60] node[lab, midway] {$(a_1b_3,a_1b_4)$} (c14.south);
  \draw[hm] (c22.north) to[bend left=40] node[lab, midway] {$(a_2b_2,a_2b_4)$} (c24.north);
  \draw[hm] (c24.north) to[bend left=40] node[lab, midway] {$(a_2b_4,a_2b_6)$} (c26.north);
  \draw[hm] (c31.south) to[bend right=30] node[lab, midway] {$(a_3b_1,a_3b_4)$} (c34.south);
  \draw[hm] (c34.south) to[bend right=30] node[lab, midway] {$(a_3b_4,a_3b_7)$} (c37.south);
  \draw[mv] (c17.south) -- (c27.north) node[midway, left, font=\scriptsize] {$(a_1b_7,a_2b_7)$};
  \draw[mv] (c25.south) -- (c35.north) node[midway, right, font=\scriptsize] {$(a_2b_5,a_3b_5)$};
\end{tikzpicture}
\caption{The path from \cref{lem:path} for $n=3$ and $p=7$ (a prime greater than $2n$). The number in each cell is its position in the Hamiltonian path. Examples of horizontal edges and their labels are shown in blue. Two vertical edges have their labels shown in red.}
\label{fig_grid}
\end{figure}
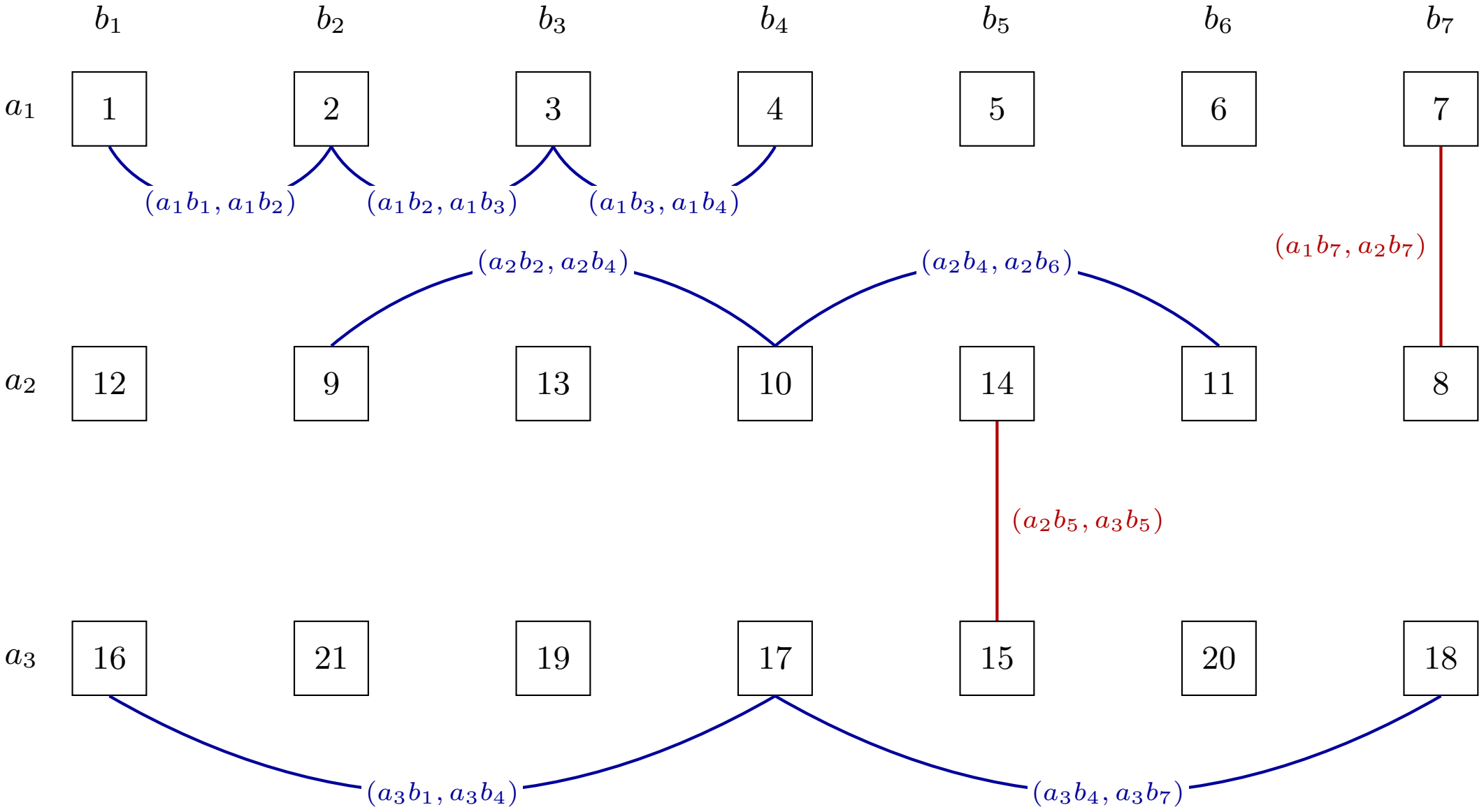

\begin{proof}
We prove the statement by explicitly constructing a Hamiltonian path.
We visualize the vertices as elements in an $n\times p$ grid, as depicted in \cref{fig_grid}. 
Therefore, we refer to an edge $(a_ib_j,a_ib_{j'})$ as \define{horizontal} and to an edge $(a_ib_j,a_{i'}b_{j})$ as \define{vertical}.
Beginning with the vertex $a_1b_1$, we construct a path by progressing through row $i$ in steps of $(i \mod p)$, i.e., using horizontal edges $(a_ib_j,a_ib_{j+i \mod p})$, moving to row $(i+1)$ by a vertical edge $(a_ib_j,a_{i+1}b_j)$ only once we have visited every entry in row $i$. 
The primality of $p$ guarantees that progressing by steps of $i \mod p$ will visit every one of the $p$ entries in the row. 
Indeed, any of $1, \dots, n$ will generate $\Z / p$ as all are relatively prime to $p$. 
Once we reach the last unvisited vertex $a_ib_j$ in row $i$, we use the vertical edge $(a_ib_j,a_{i+1}b_j)$ to move to row $i+1$. 
Therefore, each vertex in each row is visited exactly once. 
Once we reach row $n$, we have constructed the desired Hamiltonian path. 
\end{proof}

\begin{remark}\label{all_edges_in_EB_unique}
Consider the graph $G'$ with $V'=A\cup B$, and all possible edges.  
The construction we build in that proof can be seen as an ordering on the subset of edges $E_{B}\coloneqq\{b_ib_j \, | \, i\neq j=1,\dots,p\}$, simply by taking an edge $(a_ib_j,a_ib_k)$ in $G$ and considering it as the edge $b_jb_k$ in $G'$, and ordering them as in the Hamiltonian path. 
All edges in $E_B$ that are not in the path will be ordered randomly before all the edges from the path. 
We want to show that this order is well-defined, i.e., no edge appears twice. 
For each $i$, any edge $b_jb_k$, coming from $(a_ib_j,a_ib_k)$, is unique.
Indeed, such an edge goes from column $b_j$ to column $b_k$ with $j + i \equiv k \mod p$, and each row visits every column exactly once, so each pair $(k,i)$ gives at most one edge.
It remains to show that we cannot obtain the edge $b_kb_m$ from both $(a_ib_k,a_ib_m)$ and $(a_jb_k,a_jb_m)$ for $i\neq j$.
Suppose, for contradiction, that this happens. 
Then it means that we have $k + i \equiv m$ and $m + j \equiv k \mod p$. 
Adding these gives $p \mid (i + j)$. 
However, $2 \le i + j \le n + n = 2n < p,$ so we have a contradiction.  
\end{remark}

To realize this ordering geometrically, we need a construction with $\Theta(n^2)$ equal distances between $\Theta(n)$ points. For this, we turn to configurations of orthogonal unit circles due to Lenz, first described in \cite{erdos1960lenz}.

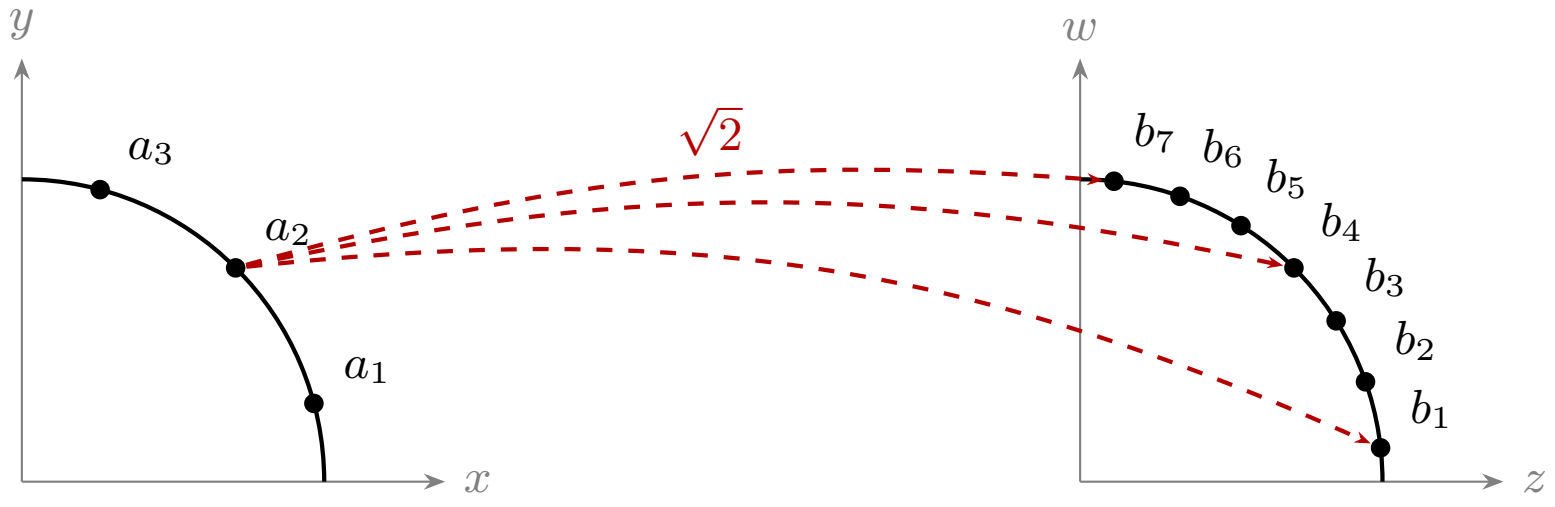
\begin{figure}[ht]
\centering
\begin{tikzpicture}[
    v/.style={circle, fill, inner sep=1.3pt},
    ax/.style={-{Stealth[length=4pt]}, gray},
    far/.style={dashed, red!70!black, -{Stealth[length=3pt]}}
  ]
  \begin{scope}[local bounding box=left]
    \draw[ax] (0,0) -- (2.8,0) node[right, font=\small] {$x$};
    \draw[ax] (0,0) -- (0,2.8) node[above, font=\small] {$y$};
    \draw[thick, black] (0:2) arc (0:90:2);
  \node[v, label={[font=\small]8:$a_1$}] (a1) at (15.0:2.0) {};
  \node[v, label={[font=\small]22:$a_2$}] (a2) at (45.0:2.0) {};
  \node[v, label={[font=\small]38:$a_3$}] (a3) at (75.0:2.0) {};
  \end{scope}
  \begin{scope}[xshift=7cm]
    \draw[ax] (0,0) -- (2.8,0) node[right, font=\small] {$z$};
    \draw[ax] (0,0) -- (0,2.8) node[above, font=\small] {$w$};
    \draw[thick, black] (0:2) arc (0:90:2);
    \node[v, label={[font=\small]6:$b_1$}] (b1) at (6.43:2.0) {};
    \node[v, label={[font=\small]19:$b_2$}] (b2) at (19.29:2.0) {};
    \node[v, label={[font=\small]32:$b_3$}] (b3) at (32.14:2.0) {};
    \node[v, label={[font=\small]45:$b_4$}] (b4) at (45.00:2.0) {};
    \node[v, label={[font=\small]58:$b_5$}] (b5) at (57.86:2.0) {};
    \node[v, label={[font=\small]71:$b_6$}] (b6) at (70.71:2.0) {};
    \node[v, label={[font=\small]84:$b_7$}] (b7) at (83.57:2.0) {};
  \end{scope}
  \draw[far][thick] (a2) to[bend left=15]  (b1);
  \draw[far][thick] (a2) to[bend left=12]  (b4);
  \draw[far][thick] (a2) to[bend left=10] node[above, font=\small, red!70!black, pos=0.55] {$\sqrt2$} (b7);
\end{tikzpicture}
\caption{Example of the vertices' configuration in \cref{vr_1hom_worstcase} for $n=3$ and $p=7$ (a prime greater than $2n$). The points $a_1,\dots,a_n$ lie on a quadrant of the unit circle in the $xy$-plane and the points $b_1,\dots,b_p$ lie on a quadrant of the unit circle in the orthogonal $zw$-plane. Two points in the same quadrant are less than $\sqrt2$ apart. Every pair $a_i$, $b_j$ is at distance exactly $\sqrt2$, so all the edges $a_ib_j$ appear at the same scale and can be ordered freely.}
\label{fig_vr_1hom_2unitcircles}
\end{figure}

\begin{theorem}\label{vr_1hom_worstcase}
    For every $n\ge 8$, there exists a Vietoris--Rips filtration on $\Theta(n)$ vertices in $\R^4$ with 2-boundary matrix $D$ such that $\# D' = \Theta(n^4)$ and $\cost{D} = \Theta(n^7)$.
\end{theorem}

\begin{proof}
We build such a filtration explicitly. 
Fix $n$ and choose a prime $p$ with $2n<p<4n$, which exists by Bertrand's postulate applied to $2n$.
We consider $n + p = \Theta (n)$ vertices, partitioned into two sets of $n$ and $p$ elements respectively, denoted by $A=\{a_i\}_{i=1}^{n}$ and $B=\{b_j\}_{j=1}^{p}$.  
We position the vertices $a_1,\dots, a_n $ in a single quadrant of the unit circle in the $xy$-plane of $\R^4$, and the vertices $b_1, \dots, b_p$ in a single quadrant of the unit circle in the orthogonal $ zw$-plane (see \cref{fig_vr_1hom_2unitcircles}). 
This ensures that all edges of the form $a_ia_j$ and $b_ib_j$ appear in the Vietoris--Rips complex before $\sqrt{2}$. 
Moreover, all edges of the form $a_ib_j$ appear exactly at $\sqrt{2}$, allowing us to order those $\Theta(n^2)$ edges and the $\Theta(n^2)$ triangles they create so that the worst-case fill-in and complexity are realized.
We order the $\Theta(n^2)$ edges appearing in the complete bipartite graph over the sets $A$ and $B$ according to the Hamiltonian path described in \cref{lem:path}. 
All the triangles over $E_A$ and $E_B$ appears before $\sqrt{2}$ according to their filtration values. 
The triangles appearing at $\sqrt{2}$ will be divided in four groups: three ordered as described below, and one consisting of all the remaining, appearing in a random order.
Later columns do not affect earlier ones, and the triangles before $\sqrt2$ (inside $A$ or $B$) only matter once a pivot moves above the edges $a_ib_j$ during the reduction. 
This however never happens in the first two groups of triangles, which are the ones forming the two cascades (see below), and thus does not affect the worst-case complexity or fill-in.
We divide the triangles into three groups: first cascade, dense cascade, and costly. 
We next describe the order of the triangles inside each group and their impact on the reduction. 
A graphical intuition for how the triangles and edges behave in the reduction is provided in \cref{fig_vr_worstcase_1,fig_vr_worstcase_2}.
\begin{figure}[h]
\centering
\begin{adjustbox}{max width=\textwidth,max totalheight=0.5\textheight}
\begin{tikzpicture}[x=0.3cm,y=0.3cm,
  ent/.style={circle,fill=black,inner sep=0pt,minimum size=4.2pt},
  fil/.style={cross out,draw=OIblue,line width=1.1pt,inner sep=0pt,minimum size=5pt},
  ghost/.style={circle,draw=black!55,line width=0.6pt,inner sep=0pt,minimum size=4.2pt},
  piv/.style={draw=OIverm,line width=1pt,inner sep=0pt,minimum size=8pt},
  lnk/.style={line width=2.6pt,line cap=round},
  grp/.style={font=\large,anchor=south,inner sep=2pt},
  brc/.style={decorate,decoration={brace,amplitude=3pt},line width=0.5pt}]
\begin{scope}[shift={(0,0)}]
  \fill[OIsky!30] (0,0) rectangle (8,-33);
  \fill[OIorange!30] (8,0) rectangle (17,-33);
  \fill[OIpurple!35] (17,0) rectangle (20,-33);
  \draw[black!35,densely dotted] (0,-18) -- (20,-18);
  \draw[black!35,densely dotted] (0,-21) -- (20,-21);
  \draw[black!35,densely dotted] (0,-27) -- (20,-27);
  \draw[black!35,densely dotted] (0,-30) -- (20,-30);
  \draw[black!55] (0,-7) -- (20,-7);
  \draw[black!55] (0,-15) -- (20,-15);
  \draw[black!55] (0,-24) -- (20,-24);
  \draw[black!55] (8,0) -- (8,-33);
  \draw[black!55] (17,0) -- (17,-33);
  \draw[black!70] (0,0) rectangle (20,-33);
  \node[grp] at (4.0,0.2) {Group~$1$};
  \node[grp] at (12.5,0.2) {Group~$2$};
  \node[grp] at (18.5,0.2) {Group~$3$};
  \foreach \c/\r in {0/25, 1/26, 2/27, 3/28, 4/29, 5/30, 6/31, 7/32}
    \draw[lnk,OIblue!75] (\c+0.5,-\r+0.5) -- (\c+0.5,-\r-0.5);
  \foreach \c/\r in {0/9, 0/24, 0/25, 1/13, 1/25, 1/26, 2/7, 2/26, 2/27, 3/11, 3/27, 3/28, 4/14, 4/28, 4/29, 5/8, 5/29, 5/30, 6/12, 6/30, 6/31, 7/10, 7/31, 7/32, 8/6, 8/23, 8/32, 9/5, 9/22, 9/25, 10/6, 10/21, 10/30, 11/3, 11/20, 11/26, 12/4, 12/19, 12/31, 13/3, 13/18, 13/24, 14/2, 14/17, 14/32, 15/1, 15/16, 15/25, 16/2, 16/15, 16/30, 17/0, 17/15, 17/21, 18/0, 18/16, 18/22, 19/0, 19/17, 19/23}
    \node[ent] at (\c+0.5,-\r-0.5) {};
  \foreach \c/\r in {0/25, 1/26, 2/27, 3/28, 4/29, 5/30, 6/31, 7/32, 8/32, 9/25, 10/30, 11/26, 12/31, 13/24, 14/32, 15/25, 16/30, 17/21, 18/22, 19/23}
    \node[piv] at (\c+0.5,-\r-0.5) {};
  \node[font=\Large,anchor=south] at (10.0,2.3) {(a) Unreduced $D$};
\end{scope}
\begin{scope}[shift={(25,0)}]
  \fill[OIsky!30] (0,0) rectangle (8,-33);
  \fill[OIorange!30] (8,0) rectangle (17,-33);
  \fill[OIpurple!35] (17,0) rectangle (20,-33);
  \draw[black!35,densely dotted] (0,-18) -- (20,-18);
  \draw[black!35,densely dotted] (0,-21) -- (20,-21);
  \draw[black!35,densely dotted] (0,-27) -- (20,-27);
  \draw[black!35,densely dotted] (0,-30) -- (20,-30);
  \draw[black!55] (0,-7) -- (20,-7);
  \draw[black!55] (0,-15) -- (20,-15);
  \draw[black!55] (0,-24) -- (20,-24);
  \draw[black!55] (8,0) -- (8,-33);
  \draw[black!55] (17,0) -- (17,-33);
  \draw[black!70] (0,0) rectangle (20,-33);
  \node[grp] at (4.0,0.2) {Group~$1$};
  \node[grp] at (12.5,0.2) {Group~$2$};
  \node[grp] at (18.5,0.2) {Group~$3$};
  \foreach \c/\r in {0/25, 1/26, 2/27, 3/28, 4/29, 5/30, 6/31, 7/32}
    \draw[lnk,OIblue!75] (\c+0.5,-\r+0.5) -- (\c+0.5,-\r-0.5);
  \foreach \c/\r in {0/9, 0/24, 0/25, 1/13, 1/25, 1/26, 2/7, 2/26, 2/27, 3/11, 3/27, 3/28, 4/14, 4/28, 4/29, 5/8, 5/29, 5/30, 6/12, 6/30, 6/31, 7/10, 7/31, 7/32, 8/6, 8/23, 9/5, 9/22, 10/6, 10/21, 11/3, 11/20, 12/4, 12/19, 13/3, 13/18, 13/24, 14/2, 14/17, 15/1, 15/16, 16/2, 16/15, 17/0, 17/15, 17/21, 18/0, 18/16, 18/22, 19/0, 19/17, 19/23}
    \node[ent] at (\c+0.5,-\r-0.5) {};
  \foreach \c/\r in {8/7, 8/8, 8/9, 8/10, 8/11, 8/12, 8/13, 8/14, 8/24, 9/9, 9/24, 10/7, 10/8, 10/9, 10/11, 10/13, 10/14, 10/24, 11/9, 11/13, 11/24, 12/7, 12/8, 12/9, 12/11, 12/12, 12/13, 12/14, 12/24, 14/7, 14/8, 14/9, 14/10, 14/11, 14/12, 14/13, 14/14, 14/24, 15/9, 15/24, 16/7, 16/8, 16/9, 16/11, 16/13, 16/14, 16/24}
    \node[fil] at (\c+0.5,-\r-0.5) {};
  \foreach \c/\r in {0/25, 1/26, 2/27, 3/28, 4/29, 5/30, 6/31, 7/32, 8/24, 9/24, 10/24, 11/24, 12/24, 13/24, 14/24, 15/24, 16/24, 17/21, 18/22, 19/23}
    \node[piv] at (\c+0.5,-\r-0.5) {};
  \node[font=\Large,anchor=south] at (10.0,2.3) {(b) Group~$2$ after additions with Group~$1$};
\end{scope}
\draw[brc] (-0.25,-6.9) -- (-0.25,-0.1) node[midway,left=3pt,font=\large] {$E_A$};
\draw[brc] (-0.25,-14.9) -- (-0.25,-7.1) node[midway,left=3pt,font=\large] {$E_B$};
\draw[brc] (-0.25,-17.9) -- (-0.25,-15.1) node[midway,left=3pt,font=\large] {$a_kb_\ast$};
\draw[brc] (-0.25,-23.9) -- (-0.25,-21.1) node[midway,left=3pt,font=\large] {$a_ib_\ast$};
\draw[brc] (-0.25,-26.9) -- (-0.25,-24.1) node[midway,left=3pt,font=\large] {$a_{r_0}b_\ast$};
\draw[brc] (-0.25,-32.9) -- (-0.25,-30.1) node[midway,left=3pt,font=\large] {$a_nb_\ast$};
\draw[brc,line width=0.7pt] (-5.0,-23.9) -- (-5.0,-15.1);
\node[rotate=90,anchor=south,font=\large,inner sep=0pt] at (-6.1,-19.5) {upper half};
\draw[brc,line width=0.7pt] (-5.0,-32.9) -- (-5.0,-24.1);
\node[rotate=90,anchor=south,font=\large,inner sep=0pt] at (-6.1,-28.5) {lower half};
\begin{scope}[shift={(6,-35.2)},every node/.append style={font=\large}]
  \begin{scope}[shift={(-4,0)}] \node[ent] at (0,0) {}; \node[anchor=west] at (0.8,0) {non-zero entry of $D$}; \end{scope}
  \begin{scope}[shift={(11.0,0)}] \node[fil] at (0,0) {}; \node[anchor=west] at (0.8,0) {fill-in}; \end{scope}
  \begin{scope}[shift={(20.0,0)}] \node[ent] at (0,0) {}; \node[piv] at (0,0) {}; \node[anchor=west] at (0.8,0) {pivot}; \end{scope}
  \begin{scope}[shift={(28.5,0)}] \draw[lnk,OIblue!75] (0,0.5) -- (0,-0.5); \node[anchor=west] at (0.8,0) {cascade step}; \end{scope}
\end{scope}
\end{tikzpicture}
\end{adjustbox}
\caption{Pictorial intuition for the 2-boundary matrix of \cref{vr_1hom_worstcase}.
In each matrix, Group~$1$ is the first cascade, Group~$2$ the dense cascade, and Group~$3$ the costly triangles. 
The rows are divided into $a_kb_\ast$ with $k\le m$ and $a_ib_\ast$ with $3m<i\le 4m$.
(a)~Initial matrix, Group~$1$ is a cascade on the lower half, with distinct labels in $E_B$.
(b)~Each Group~$2$ column runs up Group~$1$, collecting labels in $E_B$, until all share the pivot $a_{r_0}b_\ast$: they are not yet reduced.}
\label{fig_vr_worstcase_1}
\end{figure}
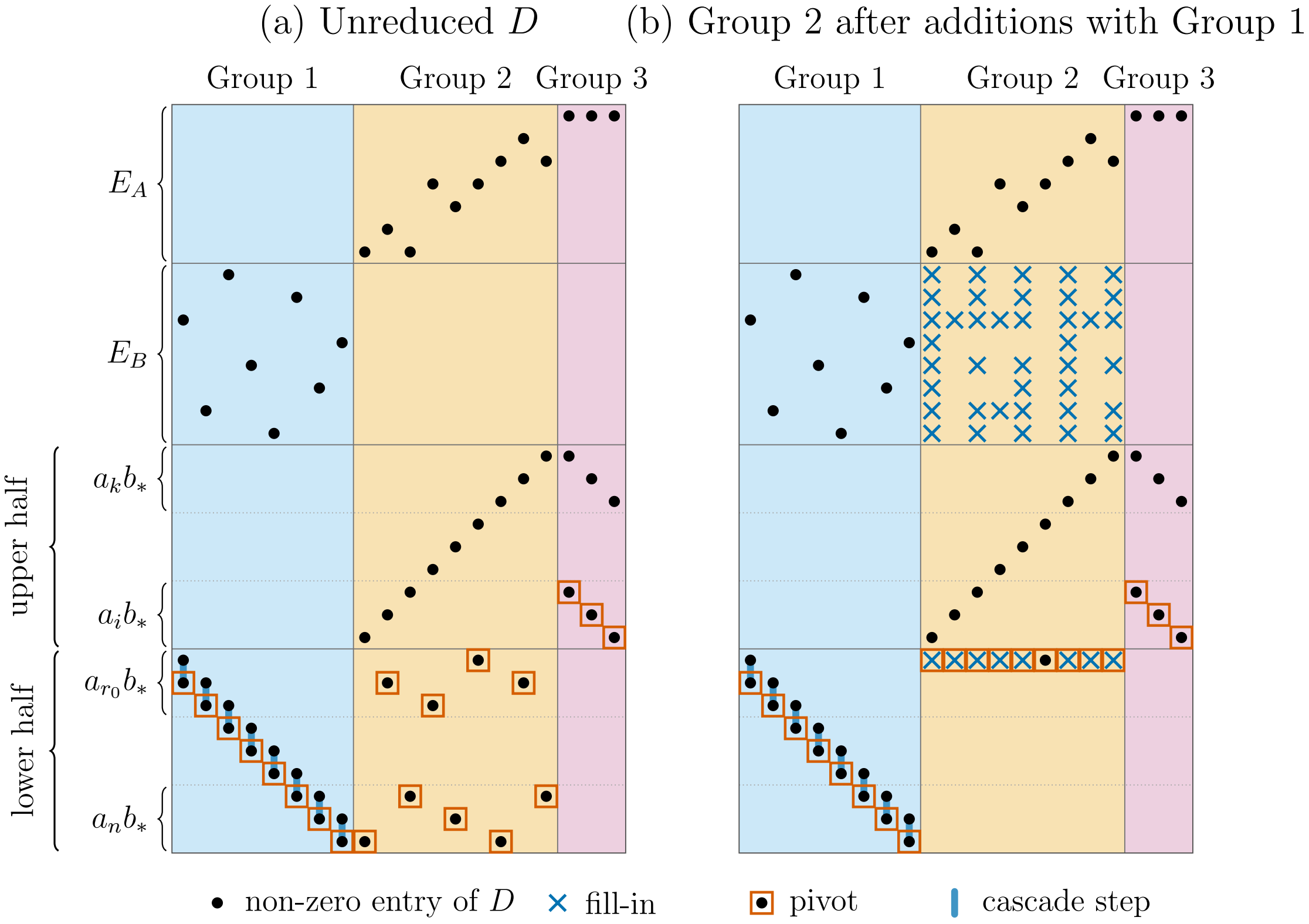

\textbf{Group 1: First cascade.}
The first group is given by the triangles encoded in the edges of the Hamiltonian path in \cref{lem:path} and ordered along it, beginning at row $\lfloor n/2\rfloor+1$.For intuition, consider the edge $(a_2b_2,a_2b_4)$ of $G$ in \cref{fig_grid}. 
This edge would correspond to the triangle with edges $b_2b_4$, $a_2b_2$, and $a_2b_4$. 
This triangle enters before the triangle with edges $b_4b_6$, $a_2b_4$, and $a_2b_6$ encoded in the edge $(a_2b_4,a_2b_6)$ in $G$.By construction, the pivot of each triangle in this collection (except for the last) is the cascade edge it shares with the following triangle in the collection, while the other cascade edge is the pivot of the previous triangle (except for the first).
Moreover, their labels all differ by \cref{all_edges_in_EB_unique}.
This gives us a cascade of size $\Theta (n^2)$ such that a column that must be added to any of the last $p$ columns (pivot in row $a_nb_\ast$) will gain at least $(n-\lfloor n/2\rfloor-1)p=\Theta(n^2)$ non-zero entries.
Note that these columns are already reduced since their pivots are all unique.

\textbf{Group 2: Dense cascade.}
The second group of triangles is obtained similarly 
to Group 1, but considering the first $\lfloor n/2\rfloor$ rows in the grid of the Hamiltonian path in \cref{lem:path}. 
They are ordered in reverse, i.e., walking the Hamiltonian path backwards. We thus progress backwards on the upper half of the grid, and number the resulting triangles $t=1,2,\dots$ in this reverse ordering, writing $u_t$ for the edge $a_ib_j$ of the $t$-th one. 
Each edge $a_ib_j$ is connected to an edge in its grid column (so that they share a vertex in $B$), alternating the choice: for odd $t$ we use the lowest edge $a_nb_j$, and for even $t$ we use the first row of the lower half of the grid, i.e., $a_{r_0}b_j$ with $r_0=\lfloor n/2\rfloor+1$. 
Writing $r=n$ or $r=r_0$ accordingly, the triangle is formed by $a_ib_j$, $a_rb_j$, and $a_ia_r$. 
During reduction, each of these $\Theta(n^2)$ triangles accumulates the 1s of the first cascade between its edge $a_rb_j$ and the start of the lower half of the grid, which corresponds to $\Theta(n^2)$ 1s when $r=n$, and at most $p$ when $r=r_0$.The resulting columns $c_t$ share the same pivot; adding $c_1, c_1+c_2,\dots,c_{t-2}+c_{t-1}$ moves the pivot of $c_t$ along $u_1,u_2,\dots$, so the reduced column is $c_t+c_{t-1}$, with unique pivot $u_{t-1}$.
Consecutive columns may only share 1s accumulated during the first row of the lower grid, which amounts to $p$ shared 1s at worst. 
Thus, every reduced column has $\Theta(n^2)-p=\Theta(n^2)$ non-zero entries. 
After reducing these columns, we have achieved the fill-in bound of $\Theta(n^4)$. Importantly, the reduction leaves this collection of now-dense columns forming another cascade with unique pivots (column $t$ contains $u_t$ and $u_{t-1}$).
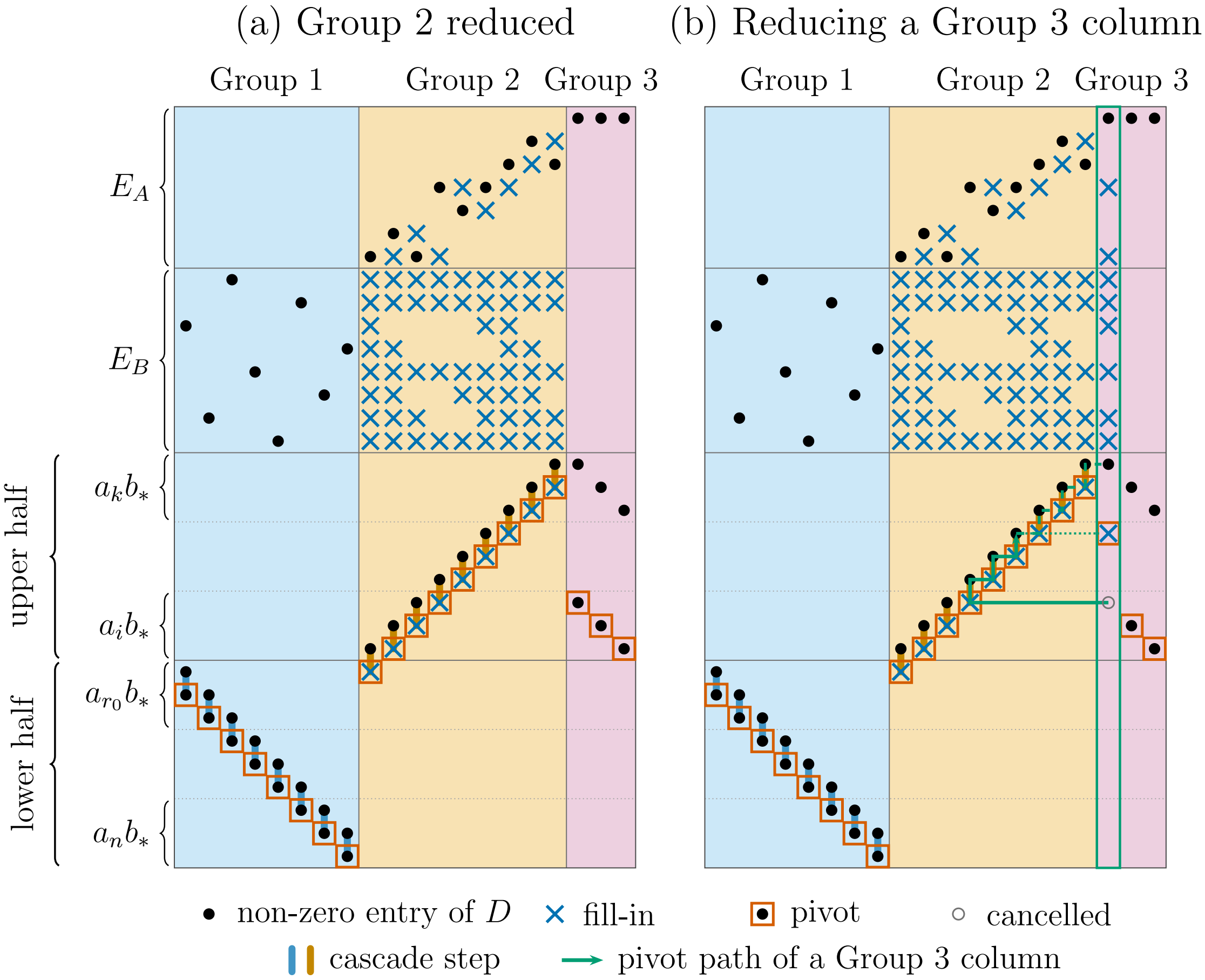
\begin{figure}
\centering
\begin{adjustbox}{max width=\textwidth,max totalheight=0.6\textheight}
\begin{tikzpicture}[x=0.3cm,y=0.3cm,
  ent/.style={circle,fill=black,inner sep=0pt,minimum size=4.2pt},
  fil/.style={cross out,draw=OIblue,line width=1.1pt,inner sep=0pt,minimum size=5pt},
  ghost/.style={circle,draw=black!55,line width=0.6pt,inner sep=0pt,minimum size=4.2pt},
  piv/.style={draw=OIverm,line width=1pt,inner sep=0pt,minimum size=8pt},
  lnk/.style={line width=2.6pt,line cap=round},
  grp/.style={font=\large,anchor=south,inner sep=2pt},
  brc/.style={decorate,decoration={brace,amplitude=3pt},line width=0.5pt}]
\begin{scope}[shift={(0,0)}]
  \fill[OIsky!30] (0,0) rectangle (8,-33);
  \fill[OIorange!30] (8,0) rectangle (17,-33);
  \fill[OIpurple!35] (17,0) rectangle (20,-33);
  \draw[black!35,densely dotted] (0,-18) -- (20,-18);
  \draw[black!35,densely dotted] (0,-21) -- (20,-21);
  \draw[black!35,densely dotted] (0,-27) -- (20,-27);
  \draw[black!35,densely dotted] (0,-30) -- (20,-30);
  \draw[black!55] (0,-7) -- (20,-7);
  \draw[black!55] (0,-15) -- (20,-15);
  \draw[black!55] (0,-24) -- (20,-24);
  \draw[black!55] (8,0) -- (8,-33);
  \draw[black!55] (17,0) -- (17,-33);
  \draw[black!70] (0,0) rectangle (20,-33);
  \node[grp] at (4.0,0.2) {Group~$1$};
  \node[grp] at (12.5,0.2) {Group~$2$};
  \node[grp] at (18.5,0.2) {Group~$3$};
  \foreach \c/\r in {0/25, 1/26, 2/27, 3/28, 4/29, 5/30, 6/31, 7/32}
    \draw[lnk,OIblue!75] (\c+0.5,-\r+0.5) -- (\c+0.5,-\r-0.5);
  \foreach \c/\r in {8/24, 9/23, 10/22, 11/21, 12/20, 13/19, 14/18, 15/17, 16/16}
    \draw[lnk,OIorange!85!black] (\c+0.5,-\r+0.5) -- (\c+0.5,-\r-0.5);
  \foreach \c/\r in {0/9, 0/24, 0/25, 1/13, 1/25, 1/26, 2/7, 2/26, 2/27, 3/11, 3/27, 3/28, 4/14, 4/28, 4/29, 5/8, 5/29, 5/30, 6/12, 6/30, 6/31, 7/10, 7/31, 7/32, 8/6, 8/23, 9/5, 9/22, 10/6, 10/21, 11/3, 11/20, 12/4, 12/19, 13/3, 13/18, 14/2, 14/17, 15/1, 15/16, 16/2, 16/15, 17/0, 17/15, 17/21, 18/0, 18/16, 18/22, 19/0, 19/17, 19/23}
    \node[ent] at (\c+0.5,-\r-0.5) {};
  \foreach \c/\r in {8/7, 8/8, 8/9, 8/10, 8/11, 8/12, 8/13, 8/14, 8/24, 9/6, 9/7, 9/8, 9/10, 9/11, 9/12, 9/13, 9/14, 9/23, 10/5, 10/7, 10/8, 10/11, 10/13, 10/14, 10/22, 11/6, 11/7, 11/8, 11/11, 11/14, 11/21, 12/3, 12/7, 12/8, 12/11, 12/12, 12/14, 12/20, 13/4, 13/7, 13/8, 13/9, 13/11, 13/12, 13/13, 13/14, 13/19, 14/3, 14/7, 14/8, 14/9, 14/10, 14/11, 14/12, 14/13, 14/14, 14/18, 15/2, 15/7, 15/8, 15/10, 15/11, 15/12, 15/13, 15/14, 15/17, 16/1, 16/7, 16/8, 16/11, 16/13, 16/14, 16/16}
    \node[fil] at (\c+0.5,-\r-0.5) {};
  \foreach \c/\r in {0/25, 1/26, 2/27, 3/28, 4/29, 5/30, 6/31, 7/32, 8/24, 9/23, 10/22, 11/21, 12/20, 13/19, 14/18, 15/17, 16/16, 17/21, 18/22, 19/23}
    \node[piv] at (\c+0.5,-\r-0.5) {};
  \node[font=\Large,anchor=south] at (10.0,2.3) {(a) Group~$2$ reduced};
\end{scope}
\begin{scope}[shift={(23,0)}]
  \fill[OIsky!30] (0,0) rectangle (8,-33);
  \fill[OIorange!30] (8,0) rectangle (17,-33);
  \fill[OIpurple!35] (17,0) rectangle (20,-33);
  \draw[black!35,densely dotted] (0,-18) -- (20,-18);
  \draw[black!35,densely dotted] (0,-21) -- (20,-21);
  \draw[black!35,densely dotted] (0,-27) -- (20,-27);
  \draw[black!35,densely dotted] (0,-30) -- (20,-30);
  \draw[black!55] (0,-7) -- (20,-7);
  \draw[black!55] (0,-15) -- (20,-15);
  \draw[black!55] (0,-24) -- (20,-24);
  \draw[black!55] (8,0) -- (8,-33);
  \draw[black!55] (17,0) -- (17,-33);
  \draw[black!70] (0,0) rectangle (20,-33);
  \node[grp] at (4.0,0.2) {Group~$1$};
  \node[grp] at (12.5,0.2) {Group~$2$};
  \node[grp] at (18.5,0.2) {Group~$3$};
  \foreach \c/\r in {0/25, 1/26, 2/27, 3/28, 4/29, 5/30, 6/31, 7/32}
    \draw[lnk,OIblue!75] (\c+0.5,-\r+0.5) -- (\c+0.5,-\r-0.5);
  \foreach \c/\r in {8/24, 9/23, 10/22, 11/21, 12/20, 13/19, 14/18, 15/17, 16/16}
    \draw[lnk,OIorange!85!black] (\c+0.5,-\r+0.5) -- (\c+0.5,-\r-0.5);
  \foreach \c/\r in {0/9, 0/24, 0/25, 1/13, 1/25, 1/26, 2/7, 2/26, 2/27, 3/11, 3/27, 3/28, 4/14, 4/28, 4/29, 5/8, 5/29, 5/30, 6/12, 6/30, 6/31, 7/10, 7/31, 7/32, 8/6, 8/23, 9/5, 9/22, 10/6, 10/21, 11/3, 11/20, 12/4, 12/19, 13/3, 13/18, 14/2, 14/17, 15/1, 15/16, 16/2, 16/15, 17/0, 17/15, 18/0, 18/16, 18/22, 19/0, 19/17, 19/23}
    \node[ent] at (\c+0.5,-\r-0.5) {};
  \foreach \c/\r in {8/7, 8/8, 8/9, 8/10, 8/11, 8/12, 8/13, 8/14, 8/24, 9/6, 9/7, 9/8, 9/10, 9/11, 9/12, 9/13, 9/14, 9/23, 10/5, 10/7, 10/8, 10/11, 10/13, 10/14, 10/22, 11/6, 11/7, 11/8, 11/11, 11/14, 11/21, 12/3, 12/7, 12/8, 12/11, 12/12, 12/14, 12/20, 13/4, 13/7, 13/8, 13/9, 13/11, 13/12, 13/13, 13/14, 13/19, 14/3, 14/7, 14/8, 14/9, 14/10, 14/11, 14/12, 14/13, 14/14, 14/18, 15/2, 15/7, 15/8, 15/10, 15/11, 15/12, 15/13, 15/14, 15/17, 16/1, 16/7, 16/8, 16/11, 16/13, 16/14, 16/16, 17/3, 17/6, 17/7, 17/8, 17/9, 17/11, 17/13, 17/14, 17/18}
    \node[fil] at (\c+0.5,-\r-0.5) {};
  \foreach \c/\r in {0/25, 1/26, 2/27, 3/28, 4/29, 5/30, 6/31, 7/32, 8/24, 9/23, 10/22, 11/21, 12/20, 13/19, 14/18, 15/17, 16/16, 17/18, 18/22, 19/23}
    \node[piv] at (\c+0.5,-\r-0.5) {};
  \draw[OIgreen,line width=1.3pt,-{Stealth[length=4pt]}] (17.5,-21.5) -- (11.5,-21.5) -- (11.5,-20.5) -- (12.5,-20.5) -- (12.5,-19.5) -- (13.5,-19.5) -- (13.5,-18.5);
  \draw[OIgreen,line width=1.1pt,dashed] (13.5,-18.5) -- (14.5,-18.5) -- (14.5,-17.5) -- (15.5,-17.5) -- (15.5,-16.5) -- (16.5,-16.5);
  \draw[OIgreen,line width=1.1pt,dashed] (16.5,-16.5) -- (16.5,-15.5) -- (17.2,-15.5);
  \foreach \r in {21}
    \node[ghost] at (17.5,-\r-0.5) {};
  \draw[OIgreen,line width=0.8pt,densely dotted] (13.9,-18.5) -- (17.1,-18.5);
  \draw[OIgreen,line width=0.9pt] (17,0) rectangle (18,-33);
  \node[font=\Large,anchor=south] at (10.0,2.3) {(b) Reducing a Group~$3$ column};
\end{scope}
\draw[brc] (-0.25,-6.9) -- (-0.25,-0.1) node[midway,left=3pt,font=\large] {$E_A$};
\draw[brc] (-0.25,-14.9) -- (-0.25,-7.1) node[midway,left=3pt,font=\large] {$E_B$};
\draw[brc] (-0.25,-17.9) -- (-0.25,-15.1) node[midway,left=3pt,font=\large] {$a_kb_\ast$};
\draw[brc] (-0.25,-23.9) -- (-0.25,-21.1) node[midway,left=3pt,font=\large] {$a_ib_\ast$};
\draw[brc] (-0.25,-26.9) -- (-0.25,-24.1) node[midway,left=3pt,font=\large] {$a_{r_0}b_\ast$};
\draw[brc] (-0.25,-32.9) -- (-0.25,-30.1) node[midway,left=3pt,font=\large] {$a_nb_\ast$};
\draw[brc,line width=0.7pt] (-5.0,-23.9) -- (-5.0,-15.1);
\node[rotate=90,anchor=south,font=\large,inner sep=0pt] at (-6.1,-19.5) {upper half};
\draw[brc,line width=0.7pt] (-5.0,-32.9) -- (-5.0,-24.1);
\node[rotate=90,anchor=south,font=\large,inner sep=0pt] at (-6.1,-28.5) {lower half};
\begin{scope}[shift={(5.5,-35)},every node/.append style={font=\large}]
  \begin{scope}[shift={(-4,0)}] \node[ent] at (0,0) {}; \node[anchor=west] at (0.8,0) {non-zero entry of $D$}; \end{scope}
  \begin{scope}[shift={(11.0,0)}] \node[fil] at (0,0) {}; \node[anchor=west] at (0.8,0) {fill-in}; \end{scope}
  \begin{scope}[shift={(20.0,0)}] \node[ent] at (0,0) {}; \node[piv] at (0,0) {}; \node[anchor=west] at (0.8,0) {pivot}; \end{scope}
  \begin{scope}[shift={(28.5,0)}] \node[ghost] at (0,0) {}; \node[anchor=west] at (0.8,0) {cancelled}; \end{scope}
\end{scope}
\begin{scope}[shift={(5.5,-37)},every node/.append style={font=\large}]
  \begin{scope}[shift={(0,0)}] \draw[lnk,OIblue!75] (-0.4,0.5) -- (-0.4,-0.5); \draw[lnk,OIorange!85!black] (0.4,0.5) -- (0.4,-0.5); \node[anchor=west] at (0.8,0) {cascade step}; \end{scope}
  \begin{scope}[shift={(12.5,0)}] \draw[OIgreen,line width=1.4pt,-{Stealth[length=5pt]}] (-1.2,0) -- (0.6,0); \node[anchor=west] at (0.8,0) {pivot path of a Group~$3$ column}; \end{scope}
\end{scope}
\end{tikzpicture}
\end{adjustbox}
\caption{Continuation of \cref{fig_vr_worstcase_1}.
(a)~Adding consecutive Group~$2$ columns turns Group~$2$ into a second cascade, now $\Theta(n^2)$-dense.
(b)~A Group~$3$ column, shown midway through its reduction, walks up this cascade: it is added to $\Theta(n^2)$ dense columns, and since there are $\Theta(n^3)$-many costly columns, the total cost is $\Theta(n^7)$.}
\label{fig_vr_worstcase_2}
\end{figure}

\textbf{Group 3: Costly.}
Now we need a collection of $\Theta(n^3)$ triangles to interact with the dense cascade formed by the (reduced) triangles in Group 2.
Let $m=\lfloor n/8\rfloor\ge 1$. For each edge $a_ib_j$ with $i = 3m+1, \dots, 4m \le \lfloor n/2 \rfloor$ and $j=1, \dots, p$, we consider the triangles formed by $a_ib_j, a_kb_j$ and $a_ia_k$, where $k=1, \dots, m$. 
Since $k\ne i$, these are valid (i.e., non-degenerate) triangles, and there are $m^2p=\Theta(n^3)$ of them. Their pivot $a_ib_j$ lies on the dense cascade, along which the reduction walks backwards until the pivot cancels with $a_kb_j$; as $k\le m<3m<i$, this takes at least $2mp=\Theta(n^2)$ additions.
The columns in the cascade are $\Theta(n^2) $-dense, so reducing these triangles results in a cost of $\Theta(n^7)$, concluding the proof.
\end{proof}

\begin{remark}\label{rem:cech}
The construction in \cref{vr_1hom_worstcase} does not produce worst-case results for the \v{C}ech filtration. 
Recall that, in a \v{C}ech filtration, an edge enters at half its length, and a triangle with sides $a\le b\le c$ enters at the radius of its minimal enclosing ball. 
If the triangle is acute, i.e., $c^2<a^2+b^2$, the minimal enclosing ball is the circumscribed ball of radius $R=\frac{abc}{4\,\mathrm{Area}}$.

Every edge $a_ib_j$ has length $\sqrt{2}$, so these edges all enter at the same value $\sqrt{2}/2$ and can be ordered freely. 
The triangles, however, cannot. 
Consider a triangle $a_ia_kb_j$. 
Its sides have lengths $d(a_i,b_j)=d(a_k,b_j)=\sqrt{2}$ and $s=d(a_i,a_k)<\sqrt{2}$, and since $2<2+s^2$ it is acute. 
It is also isosceles, so its two equal angles $A$ satisfy $A<90^\circ$, and by the law of sines
\[
R=\frac{\sqrt{2}}{2\sin A}>\frac{\sqrt{2}}{2}.
\]
The same holds for the triangles $a_ib_jb_l$, using $d(b_j,b_l)<\sqrt{2}$. 
Moreover, an isosceles triangle with legs $\sqrt{2}$ and base $s$ has $R=\frac{2}{\sqrt{8-s^2}}$, which is strictly increasing in $s$. 
Thus, every such triangle enters strictly after all of the edges $a_ib_j$, and the triangles enter in order of the length of their base: two of them have the same entrance time only if their bases have the same length. 
The order of the triangles is therefore determined by the position of the points, rather than being a free choice. 
In particular, we cannot order the $\Theta(n^2)$ triangles along the path in \cref{lem:path} as the construction requires. 
In the Vietoris--Rips filtration, on the other hand, a triangle enters together with its longest edge, which is why all of these triangles and edges enter at $\sqrt{2}$ and can be ordered as we wish.
\end{remark}

\section{Degree 1 in cohomology}\label{sec_deg1_cohom}

While a construction realizing the worst-case complexity in homology for an abstract clique filtration was already in the literature \cite{giunti_average,giunti_expected}, to the best of our knowledge, there is no construction realizing the worst case in cohomology, i.e., with the standard barcode reduction applied to the coboundary matrix. 
Therefore, we first prove, with a rather technical argument, that such a construction exists for an abstract filtration (\cref{thm:cohom}) and then we show, with a much shorter argument, that it can be realized for a Vietoris--Rips filtration in $\mathbb{R}^6$ (\cref{cor:rips_cohom}). 
The proof of \cref{thm:cohom} is similar in spirit to the proof of \cref{vr_1hom_worstcase}, although it is more convoluted. 
We begin by constructing an order on the edges, akin to the one obtained in \cref{lem:path} and \cref{all_edges_in_EB_unique}.

\begin{construction}\label{path_cohom}
Let $p>2n$ be prime. 
By Bertrand's postulate, we may take $p<4n$, so $p=\mathcal{O}(n)$. 
Let $A=\{a_i\},B=\{b_j\}$, and $C=\{c_j\}$ be sets with $|A|=n$ and $|B|=|C|=p$. 
Our goal is to obtain an order on (a subset of) the edges between $A$ and $B\cup C$, such that we consider $\Theta(n^2)$ of the edges and their order will allow us to build a cascade in \cref{thm:cohom}.
We add an edge $a_ib_j$ or $a_ic_j$ as follows. 
For $i=1$, we take $j=1,\dots,p$ but we alternate between $B$ and $C$, so that the first edges are $a_1b_1, a_1c_2, a_1b_3, \dots, a_1c_{p-1}, a_1b_p$. 
We then insert the edge $a_2b_p$. 

More generally, suppose we have enumerated all edges we wanted involving $a_i$, ending with an edge with $b_r$, and $c_t$ was the latest vertex in $C$ with an edge incident to it in the list of edges. 
Next, we consider the edges with one vertex given by $a_{i+1}$, whose first incident edge is $a_{i+1}b_r$. 
Let $k$ be the number of additions of $i+1 \bmod p$ it takes to reach $t$ starting from $r$.
If $k$ is even, we progress through the indices of the sets $B$ and $C$ in increments of $i+1$, alternating between the sets, thus adding an edge $a_{i+1}b_j$ or $a_{i+1}c_j$ accordingly. 
If $k$ is odd, we progress instead in additions of $(p-(i+1)) \bmod p$, so that we obtain an edge at index $t$ after $p-k$ steps, an even number since $p$ is odd. 
In either case, the vertex $a_{i+1}$ will not have an edge with $c_t$, but rather with $b_t$. 
Since $i+1$ is relatively prime to $p$, the vertex $a_{i+1}$ is incident to each index $j=1,\dots,p$, either in $B$ or in $C$, exactly once. 
Additionally, since each vertex $v$ in $A$ has as its first incident edge one whose other vertex is in $B$, and alternates with edges in $C$ an odd number $p$ of times, the last edge incident with $v$ is also one whose other vertex is in $B$.  

We visualize these edges in a grid with $n$ rows and $p$ columns. 
We call the edge $b_jc_k$ a \define{path edge}. 
Path edges are mostly between a vertex in $B$ and one in $C$, with exceptions detailed in the proof below.
\end{construction}

\begin{theorem}\label{thm:cohom}
    For every $n$, there exists a clique filtration on $\Theta(n)$ vertices with 2-coboundary matrix $D$ such that $\# D' = \Theta(n^5)$ and $\cost{D} = \Theta(n^7)$.
\end{theorem}

This theorem also highlights an interesting difference: contrary to what happens in homology, the coboundary matrix may get $\Theta(n^5)$-dense, since the rows have $\Theta(n^3)$ elements. 

\begin{proof}
Similarly to what we did in \cref{vr_1hom_worstcase}, we now use the enumeration of the edges in Construction~\ref{path_cohom} to guarantee that a certain order on the triangles will first achieve the worst-case fill-in, and then force $\Theta(n^3)$ triangles to go through the dense columns and achieve the worst-case complexity. 
As shown in \cite{giunti2021notes}, column-reducing the coboundary matrix is equivalent to row-reducing the boundary matrix (using bottom-to-top row operations and as pivot the column index of the \emph{leftmost} non-zero element in a row). 
Therefore, we compute the latter. 
The main difference is that now, instead of having columns getting dense, we have to build $\Theta(n^2)$ rows that need to become $\Theta(n^3)$-dense. 
Then we will have another $\Theta(n^2)$-many rows that need to go through them to be reduced, achieving the $\Theta(n^7)$ worst-case running time. 
Additionally, the cascades are now ``horizontal''.
We divide the triangles into four groups, creating the horizontal cascades and the dense rows, and their order, as well as the order of their edges, is as follows (see also \cref{fig_cohom_1} for a graphical intuition). 
In addition to the three groups of vertices from Construction~\ref{path_cohom}, we also add another set of $n$ vertices, denoted by $F=\{f_i\}$.
\begin{figure}[h]
\centering
\begin{adjustbox}{max width=\textwidth,max totalheight=0.6\textheight}
\begin{tikzpicture}[x=0.3cm,y=0.3cm,
  ent/.style={circle,fill=black,inner sep=0pt,minimum size=4.2pt},
  fil/.style={cross out,draw=OIblue,line width=1.1pt,inner sep=0pt,minimum size=5pt},
  ghost/.style={circle,draw=black!55,line width=0.6pt,inner sep=0pt,minimum size=4.2pt},
  piv/.style={draw=OIverm,line width=1pt,inner sep=0pt,minimum size=8pt},
  lnk/.style={line width=2.6pt,line cap=round},
  grp/.style={font=\large,anchor=south,inner sep=2pt},
  brc/.style={decorate,decoration={brace,amplitude=3pt},line width=0.5pt}]
\begin{scope}[shift={(0,0)}]
  \fill[OIsky!30] (0,0) rectangle (7,-13);
  \fill[OIorange!30] (7,0) rectangle (14,-13);
  \fill[OIpurple!35] (14,0) rectangle (26,-13);
  \draw[black!55] (0,-7) -- (26,-7);
  \draw[black!55] (7,0) -- (7,-13);
  \draw[black!55] (14,0) -- (14,-13);
  \draw[black!30,densely dotted] (16,0) -- (16,-13);
  \draw[black!30,densely dotted] (18,0) -- (18,-13);
  \draw[black!30,densely dotted] (20,0) -- (20,-13);
  \draw[black!30,densely dotted] (22,0) -- (22,-13);
  \draw[black!30,densely dotted] (24,0) -- (24,-13);
  \draw[black!70] (0,0) rectangle (26,-13);
  \node[grp] at (3.5,0.2) {Group~$1$};
  \node[grp] at (10.5,0.2) {Group~$2$};
  \node[grp] at (20.0,0.2) {Group~$3$};
  \foreach \c/\r in {0/7, 1/8, 2/9, 3/10, 4/11, 5/12}
    \draw[lnk,OIblue!75] (\c+0.5,-\r-0.5) -- (\c+1.5,-\r-0.5);
  \foreach \c/\r in {3/0, 13/0, 4/1, 12/1, 2/2, 11/2, 5/3, 10/3, 1/4, 9/4, 6/5, 8/5, 0/6, 7/6, 0/7, 1/7, 14/7, 15/7, 1/8, 2/8, 16/8, 17/8, 2/9, 3/9, 18/9, 19/9, 3/10, 4/10, 20/10, 21/10, 4/11, 5/11, 22/11, 23/11, 5/12, 6/12, 24/12, 25/12}
    \node[ent] at (\c+0.5,-\r-0.5) {};
  \foreach \c/\r in {3/0, 4/1, 2/2, 5/3, 1/4, 6/5, 0/6, 0/7, 1/8, 2/9, 3/10, 4/11, 5/12}
    \node[piv] at (\c+0.5,-\r-0.5) {};
  \node[font=\Large,anchor=south] at (13.0,2.3) {(a) Unreduced boundary matrix};
\end{scope}
\begin{scope}[shift={(29,0)}]
  \fill[OIsky!30] (0,0) rectangle (7,-13);
  \fill[OIorange!30] (7,0) rectangle (14,-13);
  \fill[OIpurple!35] (14,0) rectangle (26,-13);
  \draw[black!55] (0,-7) -- (26,-7);
  \draw[black!55] (7,0) -- (7,-13);
  \draw[black!55] (14,0) -- (14,-13);
  \draw[black!30,densely dotted] (16,0) -- (16,-13);
  \draw[black!30,densely dotted] (18,0) -- (18,-13);
  \draw[black!30,densely dotted] (20,0) -- (20,-13);
  \draw[black!30,densely dotted] (22,0) -- (22,-13);
  \draw[black!30,densely dotted] (24,0) -- (24,-13);
  \draw[black!70] (0,0) rectangle (26,-13);
  \node[grp] at (3.5,0.2) {Group~$1$};
  \node[grp] at (10.5,0.2) {Group~$2$};
  \node[grp] at (20.0,0.2) {Group~$3$};
  \foreach \c/\r in {0/7, 1/8, 2/9, 3/10, 4/11, 5/12}
    \draw[lnk,OIblue!75] (\c+0.5,-\r-0.5) -- (\c+1.5,-\r-0.5);
  \foreach \c/\r in {13/0, 12/1, 11/2, 10/3, 9/4, 6/5, 8/5, 7/6, 0/7, 1/7, 14/7, 15/7, 1/8, 2/8, 16/8, 17/8, 2/9, 3/9, 18/9, 19/9, 3/10, 4/10, 20/10, 21/10, 4/11, 5/11, 22/11, 23/11, 5/12, 6/12, 24/12, 25/12}
    \node[ent] at (\c+0.5,-\r-0.5) {};
  \foreach \c/\r in {6/0, 20/0, 21/0, 22/0, 23/0, 24/0, 25/0, 6/1, 22/1, 23/1, 24/1, 25/1, 6/2, 18/2, 19/2, 20/2, 21/2, 22/2, 23/2, 24/2, 25/2, 6/3, 24/3, 25/3, 6/4, 16/4, 17/4, 18/4, 19/4, 20/4, 21/4, 22/4, 23/4, 24/4, 25/4, 6/6, 14/6, 15/6, 16/6, 17/6, 18/6, 19/6, 20/6, 21/6, 22/6, 23/6, 24/6, 25/6}
    \node[fil] at (\c+0.5,-\r-0.5) {};
  \foreach \c/\r in {6/0, 6/1, 6/2, 6/3, 6/4, 6/5, 6/6, 0/7, 1/8, 2/9, 3/10, 4/11, 5/12}
    \node[piv] at (\c+0.5,-\r-0.5) {};
  \node[font=\Large,anchor=south] at (13.0,2.3) {(b) Labels after the first cascade};
\end{scope}
\draw[brc] (-0.25,-6.9) -- (-0.25,-0.1) node[midway,left=3pt,font=\large,align=right] {labels};
\draw[brc] (-0.25,-12.9) -- (-0.25,-7.1) node[midway,left=3pt,font=\large,align=right] {cascade\\edges};
\draw[-{Stealth[length=4pt]},line width=0.8pt] (-9.3,-12.5) -- (-9.3,-0.5) node[midway,rotate=90,above=1pt,font=\normalsize] {reduction order};
\begin{scope}[shift={(3.5,-15.2)},every node/.append style={font=\large}]
  \begin{scope}[shift={(-5,0)}] \node[ent] at (0,0) {}; \node[anchor=west] at (0.8,0) {non-zero entry of $D$}; \end{scope}
  \begin{scope}[shift={(11.0,0)}] \node[fil] at (0,0) {}; \node[anchor=west] at (0.8,0) {fill-in}; \end{scope}
  \begin{scope}[shift={(20.0,0)}] \node[ent] at (0,0) {}; \node[piv] at (0,0) {}; \node[anchor=west] at (0.8,0) {pivot (leftmost)}; \end{scope}
  \begin{scope}[shift={(33.5,0)}] \draw[lnk,OIblue!75] (-0.5,0) -- (0.5,0); \node[anchor=west] at (0.8,0) {cascade step}; \end{scope}
\end{scope}
\end{tikzpicture}
\end{adjustbox}
\caption{Pictorial example of a boundary matrix from \cref{thm:cohom}, reduced by rows. Group~$4$ and the rows of edges reduced after the labels are omitted.
(a)~The cascade rows form a horizontal cascade on Group~$1$; the label rows are ordered so that $l_1$ (bottom), $l_N, l_2, l_{N-1},\dots$ are reduced in this order.
(b)~Each label row $l_k$ after adding the cascade rows $e_k,\dots,e_{N-1}$: all have their pivot at $\tau_N$, and $l_k$ has collected the Group~$3$ entries of $e_k,\dots,e_{N-1}$.}
\label{fig_cohom_1}
\end{figure}
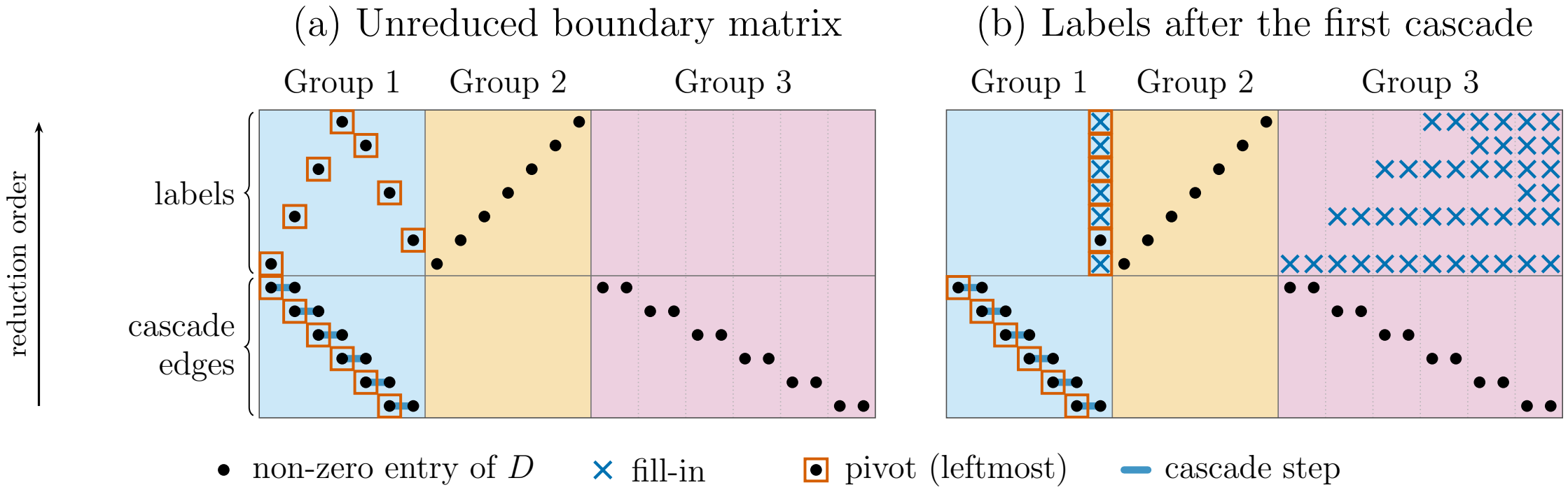

\textbf{Group~$1$: First cascade.} 
The first group of triangles will give us the first cascade.
Group~$1$ consists of the triangles formed by a path edge $b_jc_k$ in row $i$ of the grid along with the two edges $a_ib_j$ and $a_ic_k$ of row $i$ to $a_i$, together with the triangles formed by connecting the last path edge of row $i$ to $a_{i+1}$ for each $i<n$. 
We separate the edges of these triangles into \define{cascade edges}, \define{labels}, and \define{extra edges}, so that consecutive triangles share exactly one cascade edge. 
Each triangle will have a cascade edge and a label, and may have as a third edge an extra edge or another cascade edge, as described below.
For the first triangle $a_1b_1c_2$, let $a_1b_1$ be extra, let $a_1c_2$ be a cascade edge (since the next triangle shares this edge), and let $b_1c_2$ be the first label $l_1$. 
For most triangles, the label will be the path edge and the other two edges will be cascade edges.
The exceptions occur where we jump between rows in the grid. 
For $i<n$, let $c_tb_r$ be the last path edge of row $i$. The last triangle of row $i$ connecting to $a_i$ is $a_ib_rc_t$, the $(ip-1)$-th triangle of Group 1. 
We let its label be $a_ib_r$, so its cascade edges are $a_ic_t$ and $b_rc_t$. 
The next triangle, the $ip$-th, connects the same path edge to $a_{i+1}$, resulting in $a_{i+1}b_rc_t$. 
Its cascade edges are $b_rc_t$ and $a_{i+1}b_r$, the first entry of row $i+1$, and we let its label be $a_{i+1}c_t$. 
This is where our choice above of which additions to make is crucial. 
Since $c_t$ does not appear in row $i+1$, the edge $a_{i+1}c_t$ is not a cascade edge, so it is free to be a label. 
Similarly, $a_ib_r$ is not a cascade edge, since row $i$ visits the column of $b_r$ only at its end.
The labels are unique, and none of them are cascade edges. 
A label $b_jc_{j'}$ from row $i$ satisfies $j'-j \equiv \pm i \pmod p$. 
Since $p>2n$, the residues $\pm 1, \dots, \pm n$ are pairwise distinct modulo $p$, so labels from different rows are different, as in \cref{lem:path} and \cref{all_edges_in_EB_unique}. 
The cascade edge $b_rc_t$ at the end of row $i$ is not a label by construction. 
Finally, each $a_i$ appears in at most two labels, $a_ib_r$ at the end of row $i$ and $a_ic_t$ at the start of row $i$, and these are distinct since one contains a vertex of $B$ and the other contains a vertex of $C$.
The final triangle in this cascade is $a_nb_sc_m$, where $c_mb_s$ is the last path edge of row $n$. 
We designate the edge $a_nb_s$ as extra, keeping $a_nc_m$ as a cascade edge and $b_sc_m$ as the label. 

Rows $1,\dots,n-1$ each contribute $p$ triangles and row $n$ contributes $p-1$, so Group 1 has $N=np-1$ triangles. 
Their labels are $l_1,\dots,l_N$, and there are $N-1$ cascade edges $e_1,\dots,e_{N-1}$, where $e_k$ is shared by the $k$-th and $(k+1)$-th triangles.
We order these triangles and the cascade edges according to the path. 
All labels come before all cascade edges, and they appear in the filtration in the reverse of the order $l_1, l_N, l_2, l_{N-1}, l_3, \dots$.
That is, $l_1$ is the last label in the filtration, $l_N$ is second to last, and so on. 
Since the rows are reduced from bottom to top, the label rows are reduced in the order displayed. Finally, the two extra edges come before all labels and cascade edges.

\textbf{Group~$2$: Dense cascade.} 
This group of triangles comes after Group~$1$. 
For each label $l_k$, let $\sigma_k$ be the triangle formed by connecting $l_k$ to $f_1$, the first vertex in $F$. 
We order these triangles in the order in which the label rows are reduced (i.e., $\sigma_1, \sigma_N, \sigma_2, \sigma_{N-1}, \dots$), which is the reverse of the order in which the labels appear in the filtration. 
The ordering of the other edges of these triangles does not matter, as long as they come before the edges from Group~$1$.

\textbf{Group~$3$: Costly.} Next, we form the triangles consisting of a cascade edge and a vertex of $F$. 
There are $n$ of these triangles for every cascade edge. 
This collection comes after Group~$2$, and the order within it has no effect on the complexity. 
The edges of these triangles that have not already been ordered come before the Group~$2$ edges, so that their rows are reduced after the rows of the edges of Groups $1$ and $2$. 
Their order within that collection is also irrelevant.

\textbf{Group~$4$: Irrelevant.} 
We put all remaining triangles of the 2-skeleton on $A\cup B\cup C\cup F$ after Group~$3$, with their edges appearing in the filtration before Group~$3$ edges. 
As they only add entries to the rows and do not change the pivots used below, we will not consider them further.

\textbf{Reduction.} 
We reduce the rows from bottom to top, where the pivot of a row is its leftmost non-zero entry, and we add a lower row whenever it shares a pivot column. 
See \cref{fig_cohom_1,fig_cohom_2} for an illustration.
For ease, we say that a row has its pivot at a triangle $\sigma$ if its leftmost non-zero entry lies in the column of $\sigma$, and often refer to a row of an edge by the name of the edge itself. 
During reduction, the cascade rows will be added to each label row, so that each label row accumulates the non-zero entries of the cascade rows in Group~$3$.

Let $\tau_k$ denote the $k$-th triangle of Group~$1$, so that $l_k$ is the label of $\tau_k$, and the cascade edge $e_k$ lies in exactly two triangles of Group~$1$, $\tau_k$ and $\tau_{k+1}$. 
Each label lies in exactly one triangle of Group~$1$, namely $\tau_k$, and exactly one of Group~$2$, namely $\sigma_k$, while no triangle of Group~$2$ contains a cascade edge.
Let $t_0, t_1, t_2, t_3, \dots = 1, N, 2, N-1, \dots$ be the order in which the label rows are reduced, where $N=\Theta(n^2)$, and for $1 \le k \le N$ let $r_k$ denote the sum of the label row $l_k$ with its triangle row and all later cascade rows, i.e., the rows of $l_k, e_k, e_{k+1}, \dots, e_{N-1}$. 
Since the cascade edges come last in the filtration and the labels come directly before them, the label rows are reduced using only the cascade rows and the label rows reduced before them. 
All other edges come earlier in the filtration, so their rows are reduced afterwards.
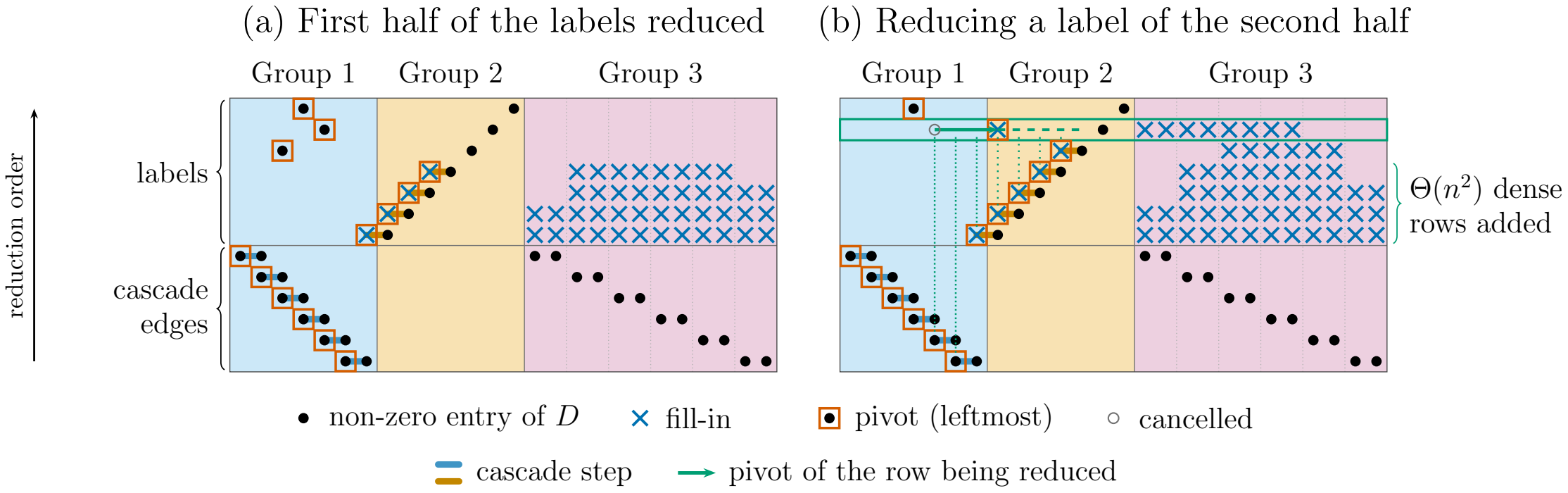
\begin{figure}[h]
\centering
\begin{adjustbox}{max width=\textwidth,max totalheight=0.6\textheight}
\begin{tikzpicture}[x=0.3cm,y=0.3cm,
  ent/.style={circle,fill=black,inner sep=0pt,minimum size=4.2pt},
  fil/.style={cross out,draw=OIblue,line width=1.1pt,inner sep=0pt,minimum size=5pt},
  ghost/.style={circle,draw=black!55,line width=0.6pt,inner sep=0pt,minimum size=4.2pt},
  piv/.style={draw=OIverm,line width=1pt,inner sep=0pt,minimum size=8pt},
  lnk/.style={line width=2.6pt,line cap=round},
  grp/.style={font=\large,anchor=south,inner sep=2pt},
  brc/.style={decorate,decoration={brace,amplitude=3pt},line width=0.5pt}]
\begin{scope}[shift={(0,0)}]
  \fill[OIsky!30] (0,0) rectangle (7,-13);
  \fill[OIorange!30] (7,0) rectangle (14,-13);
  \fill[OIpurple!35] (14,0) rectangle (26,-13);
  \draw[black!55] (0,-7) -- (26,-7);
  \draw[black!55] (7,0) -- (7,-13);
  \draw[black!55] (14,0) -- (14,-13);
  \draw[black!30,densely dotted] (16,0) -- (16,-13);
  \draw[black!30,densely dotted] (18,0) -- (18,-13);
  \draw[black!30,densely dotted] (20,0) -- (20,-13);
  \draw[black!30,densely dotted] (22,0) -- (22,-13);
  \draw[black!30,densely dotted] (24,0) -- (24,-13);
  \draw[black!70] (0,0) rectangle (26,-13);
  \node[grp] at (3.5,0.2) {Group~$1$};
  \node[grp] at (10.5,0.2) {Group~$2$};
  \node[grp] at (20.0,0.2) {Group~$3$};
  \foreach \c/\r in {0/7, 1/8, 2/9, 3/10, 4/11, 5/12}
    \draw[lnk,OIblue!75] (\c+0.5,-\r-0.5) -- (\c+1.5,-\r-0.5);
  \foreach \c/\r in {9/3, 8/4, 7/5, 6/6}
    \draw[lnk,OIorange!85!black] (\c+0.5,-\r-0.5) -- (\c+1.5,-\r-0.5);
  \foreach \c/\r in {3/0, 13/0, 4/1, 12/1, 2/2, 11/2, 10/3, 9/4, 8/5, 7/6, 0/7, 1/7, 14/7, 15/7, 1/8, 2/8, 16/8, 17/8, 2/9, 3/9, 18/9, 19/9, 3/10, 4/10, 20/10, 21/10, 4/11, 5/11, 22/11, 23/11, 5/12, 6/12, 24/12, 25/12}
    \node[ent] at (\c+0.5,-\r-0.5) {};
  \foreach \c/\r in {9/3, 16/3, 17/3, 18/3, 19/3, 20/3, 21/3, 22/3, 23/3, 8/4, 16/4, 17/4, 18/4, 19/4, 20/4, 21/4, 22/4, 23/4, 24/4, 25/4, 7/5, 14/5, 15/5, 16/5, 17/5, 18/5, 19/5, 20/5, 21/5, 22/5, 23/5, 24/5, 25/5, 6/6, 14/6, 15/6, 16/6, 17/6, 18/6, 19/6, 20/6, 21/6, 22/6, 23/6, 24/6, 25/6}
    \node[fil] at (\c+0.5,-\r-0.5) {};
  \foreach \c/\r in {3/0, 4/1, 2/2, 9/3, 8/4, 7/5, 6/6, 0/7, 1/8, 2/9, 3/10, 4/11, 5/12}
    \node[piv] at (\c+0.5,-\r-0.5) {};
  \node[font=\Large,anchor=south] at (13.0,2.3) {(a) First half of the labels reduced};
\end{scope}
\begin{scope}[shift={(29,0)}]
  \fill[OIsky!30] (0,0) rectangle (7,-13);
  \fill[OIorange!30] (7,0) rectangle (14,-13);
  \fill[OIpurple!35] (14,0) rectangle (26,-13);
  \draw[black!55] (0,-7) -- (26,-7);
  \draw[black!55] (7,0) -- (7,-13);
  \draw[black!55] (14,0) -- (14,-13);
  \draw[black!30,densely dotted] (16,0) -- (16,-13);
  \draw[black!30,densely dotted] (18,0) -- (18,-13);
  \draw[black!30,densely dotted] (20,0) -- (20,-13);
  \draw[black!30,densely dotted] (22,0) -- (22,-13);
  \draw[black!30,densely dotted] (24,0) -- (24,-13);
  \draw[black!70] (0,0) rectangle (26,-13);
  \node[grp] at (3.5,0.2) {Group~$1$};
  \node[grp] at (10.5,0.2) {Group~$2$};
  \node[grp] at (20.0,0.2) {Group~$3$};
  \foreach \c/\r in {0/7, 1/8, 2/9, 3/10, 4/11, 5/12}
    \draw[lnk,OIblue!75] (\c+0.5,-\r-0.5) -- (\c+1.5,-\r-0.5);
  \foreach \c/\r in {10/2, 9/3, 8/4, 7/5, 6/6}
    \draw[lnk,OIorange!85!black] (\c+0.5,-\r-0.5) -- (\c+1.5,-\r-0.5);
  \draw[OIgreen,line width=0.9pt] (0,-1) rectangle (26,-2);
  \foreach \c/\r in {3/0, 13/0, 12/1, 11/2, 10/3, 9/4, 8/5, 7/6, 0/7, 1/7, 14/7, 15/7, 1/8, 2/8, 16/8, 17/8, 2/9, 3/9, 18/9, 19/9, 3/10, 4/10, 20/10, 21/10, 4/11, 5/11, 22/11, 23/11, 5/12, 6/12, 24/12, 25/12}
    \node[ent] at (\c+0.5,-\r-0.5) {};
  \foreach \c/\r in {7/1, 14/1, 15/1, 16/1, 17/1, 18/1, 19/1, 20/1, 21/1, 10/2, 18/2, 19/2, 20/2, 21/2, 22/2, 23/2, 9/3, 16/3, 17/3, 18/3, 19/3, 20/3, 21/3, 22/3, 23/3, 8/4, 16/4, 17/4, 18/4, 19/4, 20/4, 21/4, 22/4, 23/4, 24/4, 25/4, 7/5, 14/5, 15/5, 16/5, 17/5, 18/5, 19/5, 20/5, 21/5, 22/5, 23/5, 24/5, 25/5, 6/6, 14/6, 15/6, 16/6, 17/6, 18/6, 19/6, 20/6, 21/6, 22/6, 23/6, 24/6, 25/6}
    \node[fil] at (\c+0.5,-\r-0.5) {};
  \foreach \c/\r in {3/0, 7/1, 10/2, 9/3, 8/4, 7/5, 6/6, 0/7, 1/8, 2/9, 3/10, 4/11, 5/12}
    \node[piv] at (\c+0.5,-\r-0.5) {};
  \draw[OIgreen,line width=1.3pt,-{Stealth[length=4pt]}] (4.5,-1.5) -- (7.5,-1.5);
  \draw[OIgreen,line width=1.1pt,dashed] (7.5,-1.5) -- (11.5,-1.5);
  \draw[OIgreen,line width=0.7pt,densely dotted] (4.5,-1.85) -- (4.5,-11.15);
  \draw[OIgreen,line width=0.7pt,densely dotted] (5.5,-1.85) -- (5.5,-12.15);
  \draw[OIgreen,line width=0.7pt,densely dotted] (6.5,-1.85) -- (6.5,-6.15);
  \draw[OIgreen,line width=0.7pt,dotted] (7.5,-1.85) -- (7.5,-5.15);
  \draw[OIgreen,line width=0.7pt,dotted] (8.5,-1.85) -- (8.5,-4.15);
  \draw[OIgreen,line width=0.7pt,dotted] (9.5,-1.85) -- (9.5,-3.15);
  \draw[OIgreen,line width=0.7pt,dotted] (10.5,-1.85) -- (10.5,-2.15);
  \foreach \c in {4}
    \node[ghost] at (\c+0.5,-1.5) {};
  \draw[brc,OIgreen] (26.3,-3.1) -- (26.3,-6.9) node[midway,right=3pt,font=\large,align=left,text=black]{$\Theta(n^2)$ dense\\rows added};
  \node[font=\Large,anchor=south] at (13.0,2.3) {(b) Reducing a label of the second half};
\end{scope}
\draw[brc] (-0.25,-6.9) -- (-0.25,-0.1) node[midway,left=3pt,font=\large,align=right] {labels};
\draw[brc] (-0.25,-12.9) -- (-0.25,-7.1) node[midway,left=3pt,font=\large,align=right] {cascade\\edges};
\draw[-{Stealth[length=4pt]},line width=0.8pt] (-9.3,-12.5) -- (-9.3,-0.5) node[midway,rotate=90,above=1pt,font=\normalsize] {reduction order};
\begin{scope}[shift={(8.5,-15.2)},every node/.append style={font=\large}]
  \begin{scope}[shift={(-5,0)}] \node[ent] at (0,0) {}; \node[anchor=west] at (0.8,0) {non-zero entry of $D$}; \end{scope}
  \begin{scope}[shift={(11.0,0)}] \node[fil] at (0,0) {}; \node[anchor=west] at (0.8,0) {fill-in}; \end{scope}
  \begin{scope}[shift={(20.0,0)}] \node[ent] at (0,0) {}; \node[piv] at (0,0) {}; \node[anchor=west] at (0.8,0) {pivot (leftmost)}; \end{scope}
  \begin{scope}[shift={(33.5,0)}] \node[ghost] at (0,0) {}; \node[anchor=west] at (0.8,0) {cancelled}; \end{scope}
\end{scope}
\begin{scope}[shift={(10.5,-17.8)},every node/.append style={font=\large}]
  \begin{scope}[shift={(0,0)}] \draw[lnk,OIblue!75] (-0.6,0.4) -- (0.4,0.4); \draw[lnk,OIorange!85!black] (-0.6,-0.4) -- (0.4,-0.4); \node[anchor=west] at (0.8,0) {cascade step}; \end{scope}
  \begin{scope}[shift={(12.0,0)}] \draw[OIgreen,line width=1.4pt,-{Stealth[length=5pt]}] (-1.2,0) -- (0.6,0); \node[anchor=west] at (0.8,0) {pivot of the row being reduced}; \end{scope}
\end{scope}
\end{tikzpicture}
\end{adjustbox}
\caption{Illustration of the reduction in \cref{thm:cohom}, steps after the ones in \cref{fig_cohom_1}.
(a)~After the first half of the label rows is reduced, they are $\Theta(n^3)$-dense and their pivots form a second cascade on Group~$2$.
(b)~A label row of the second half, shown midway through its reduction: its pivot moves right through the first cascade and then through the dense cascade, so it is added to $\Theta(n^2)$ rows that are $\Theta(n^3)$-dense, for a total cost of $\Theta(n^7)$.}
\label{fig_cohom_2}
\end{figure}

The row of $e_k$ has exactly two entries in Group~$1$, at $\tau_k$ and $\tau_{k+1}$, no entries in Group~$2$, and $n$ entries in Group~$3$, coming from the triangles formed by $e_k$ and the vertices of $F$. 
It has its pivot at $\tau_k$. 
These are distinct triangles for distinct $k$, so the cascade rows do not change during reduction.
Since consecutive triangles of Group~$1$ share a cascade edge, adding the row of $e_k$ to a label row with its pivot at $\tau_k$ cancels the entry at $\tau_k$ and moves the pivot one column to the right, to $\tau_{k+1}$, where $e_{k+1}$ has its pivot.

The first label row reduced is that of $l_1$, which has its pivot at $\tau_1$, where $e_1$ also has its pivot. 
The rows of $e_1, \dots, e_{N-1}$ are added to it consecutively, and its pivot ends at $\tau_N$. 
No cascade row has its pivot at $\tau_N$, since $a_nb_s$ is an extra edge rather than a cascade edge, so the reduced row of $l_1$ is $\rho_0 = r_1$, with its pivot at $\tau_N$. 
We will use $\rho_i$ to denote a fully reduced row in this argument, while $r_j$ is our notation for the row after the necessary first cascade rows are added to it. 
We made $a_1b_1$ and $a_nb_s$ extra edges so that their reductions happen after the label rows and thus play no part here. 
The row $\rho_0$ contains the $n(N-1)$ entries in Group~$3$ coming from the cascade edges, so it is $\Theta(n^3)$-dense.

The next row to be reduced after the row of $l_1$ is the row of $l_N$, whose only entries in Groups $1$ and $2$ are at $\tau_N$ and $\sigma_N$. Since no cascade row has its pivot at $\tau_N$, no cascade row is added. 
However, the previously reduced row $\rho_0$ has its pivot at $\tau_N$, so we add $\rho_0$ to $l_N$. 
This cancels the entry at $\tau_N$, and the row gains the $\Theta(n^3)$ non-zero entries of $\rho_0$, leaving $\rho_1 = r_N + r_1$.
By our ordering of Group~$2$, $\rho_1$ has its pivot at $\sigma_1$, the first triangle of Group~$2$. No row below has its pivot at $\sigma_1$, so the reduction stops after one addition, with a $\Theta(n^3)$-dense row.

We now consider the remaining labels. 
We claim that for $m \ge 1$ the reduced row of $l_{t_m}$ is $\rho_m = r_{t_m} + r_{t_{m-1}}$, with its pivot at $\sigma_{t_{m-1}}$, which we prove by induction on $m$.
After the cascade rows are added, the row of $l_{t_m}$ is $r_{t_m}$, which has its pivot at $\tau_N$, where $\rho_0$ has its pivot. 
Since $\rho_0=r_{t_0}$ and, by induction, $\rho_j=r_{t_j}+r_{t_{j-1}}$ for $1\le j<m$, adding $\rho_0,\dots,\rho_j$ gives $r_{t_m}+r_{t_j}$, whose pivot $\sigma_{t_j}$ (which precedes $\sigma_{t_m}$) is, for $j<m-1$, that of $\rho_{j+1}$. So $\rho_0,\dots,\rho_{m-1}$ are added in turn, and $\rho_m=r_{t_m}+r_{t_{m-1}}$.
When $t_m \le N/2$, at least half of the cascade rows are added along the way, and when $t_m > N/2$, fewer than half are.
By design, consecutive labels in our order lie at opposite ends of the remaining range, 
so $|t_m-t_{m-1}|=N-m$.
Thus, $\rho_m$ has at least $n(N-m)$ non-zero entries. 
In particular, each of the first $N/2$ label rows reduced has at least $nN/2 = \Theta(n^3)$ entries.
With the first (in reduction order) half of the label rows reduced, we have at least $N/2 = \Theta(n^2)$ rows which are $\Theta(n^3)$-dense, so the fill-in is $\Theta(n^5)$. 
Their pivots are now at distinct triangles of Group~$2$ and form another cascade of length $\Theta(n^2)$ there.
The remaining $\Theta(n^2)/2=\Theta(n^2)$ label rows of the form $l_{t_m}$ for $m \ge N/2$ undergo a similar reduction to the first half that was reduced, resulting in their pivots being in the same column as the pivot of the reduced row of $l_1$ after passing through the first cascade.
Their reduction then requires the addition of $\rho_0, \dots, \rho_{m-1}$, which include the rows $\rho_0, \dots, \rho_{N/2-1}$, each with at least $\Theta(n^3)$ non-zero entries.
Hence, we have $\Theta(n^2)$ rows, each requiring $\Theta(n^2)$ additions of $\Theta(n^3)$-dense rows, achieving a cost of $\Theta(n^7)$.
\end{proof}

\begin{corollary}\label{cor:rips_cohom}
    For every $n$, there exists a Vietoris--Rips filtration on $\Theta(n)$ vertices in $\R^6$ with 2-boundary matrix $D$ such that $\# D' = \Theta(n^5)$ and $\cost{D} = \Theta(n^7)$.
\end{corollary}

\begin{proof}
    We embed the construction from \cref{thm:cohom} in $\R^6$ by putting $A$ and $F$ on a single quadrant of the unit circle in the $x_1x_2$-plane, $B$ on a single quadrant of the unit circle in the $x_3x_4$-plane, and $C$ on a single quadrant of the unit circle in the $x_5x_6$-plane. Two points on the same unit circle are then less than $\sqrt{2}$ apart, and two points on different circles are exactly $\sqrt{2}$ apart.

    Since every triangle used in the construction has at least one edge crossing between two unit circles, they all have an entrance time of $\sqrt{2}$. Triangles contained within $K_A, K_B, K_C, K_F$ and $K_{A,F}$ will appear earlier, but their entries will be above all the edges we used in the construction. Their reduction then happens after all other rows, and will thus not interfere.

    The edges that were crucial to order specifically in the construction were of triangles of the form $a_ib_jc_k$, all of which have entrance time $\sqrt{2}$. We are then free to order them as we did above. We order all other edges with entrance time $\sqrt{2}$ before Group~$1$ edges, and all edges of the form $a_if_j$ will naturally come before these. Being above the label edges ensures they will not change our reduction argument.
\end{proof}

\section{Probabilistic bounds}\label{sec_bounds}

In this section, we fix a filtered simplicial complex $K$ over $n$ vertices and consider its $k$-boundary matrix $D$, whose columns and rows are the $k$-simplices and the $(k-1)$-simplices of $K$, respectively. 
Thus, $D$ has $r = \binom{n}{k}= \Theta(n^{k})$ rows and $c = \binom{n}{k+1} = \Theta(n^{k+1})$ columns. 
We also assume the filtration is in good order.
\medskip

We begin by recalling some naive upper bounds for the fill-in $\# D'$ and the cost of reduction $\cost{D}$. 
Since there are $\Theta(n^{k})$ columns that can have a unique pivot, each of which could have $\mathcal{O}(n^{k})$ non-zero entries, $\# D' = \mathcal{O}(n^{2k})$.
As mentioned previously, $\# D = c(k+1) =  \binom{n}{k+1}(k+1) = \mathcal{O}(n^{k+1})$.
As for cost, for each of the $\mathcal{O}(n^{k+1})$ columns of $D$, reduction could force us to add up to $\mathcal{O}(n^{k})$ other columns (not $\mathcal{O}(n^{k+1})$ since the pivots of those added must be unique), each of which has at worst $\mathcal{O}(n^{k})$ non-zero elements.
This yields a worst case of $\mathcal{O}(n^{3k+1})$ bitflips.

It is well known that this theoretical worst case is quite far from both experimental \cite{phat_paper, roadmap} and expected behavior \cite{giunti_average,giunti_expected}. 
In particular, the authors of the latter showed that if $D'$ is the reduced $k$-boundary matrix of the \v{C}ech or Vietoris--Rips filtration $\mathcal{F}(X_n)$, then 
\[
\mathbb{E}(\# D')=\mathcal{O}(n^2\log^{2k-2}n+n^{k}), \qquad \text{ and } \qquad
\cost{D}=\mathcal{O}(n^{k+3}\log^{2k-2}n+n^{2k+1}) \, .
\]

We show that finding a filtration that achieves the worst-case complexity is quite difficult. 

\begin{proposition}\label{vr_cech_bounds}
    Let $D$ be the $k$-boundary matrix of the \v{C}ech or Vietoris--Rips filtration $\mathcal{F}(X_n)$ for $k \ge 2$ over a set of points $X$ sampled uniformely from the unit cube in $\mathbb{R}^d$.
    Then for all $\eps > 0$,
    \begin{align}
      &\lim_{n \to \infty} \P(\# D' \ge n^{k+\eps}) = 0 \label{eq_prop_fillin} \\
      & \lim_{n \to \infty} \P(\cost{D} \ge n^{2k+1+\eps}) = 0 \label{eq_prop_cost}
    \end{align}
\end{proposition}

\begin{proof}
    Since $\mathbb{E}(\# D') = \mathcal{O}(n^2 \log^{2k-2}n + n^{k})$, we know that $\mathbb{E}(\# D') \le c(n^2 \log^{2k-2}n + n^{k})$ for some $c \ge 0$ and for sufficiently large $n$.
    Since $\#D'$ is a nonnegative random variable with finite expectation, Markov's inequality~\cite[Theorem~1.10.2]{hogg2019intro} gives us
    \[
        \P(\# D' \ge n^{k+\eps}) \le \frac{\mathbb{E}(\# D')}{n^{k+\eps}} \le \frac{c(n^2 \log^{2k-2}n + n^{k})}{n^{k+\eps}} = \frac{c\log^{2k-2}n}{n^{k-2+\eps}} + \frac{c}{n^\eps} \to 0
    \]
    for $k \ge 2$.
    From the above bound and monotonicity of expectation, 
    \[
        \mathbb{E}(\cost{D}) \le \mathbb{E}\left( \binom{n}{k+1} \# D' \right) = \mathcal{O}(n^{k+1})\mathcal{O}(n^2 \log^{2k-2}n + n^{k}) = \mathcal{O}(n^{k+3}\log^{2k-2}n+n^{2k+1}).
    \]
    The result for $\cost{D}$ then follows similarly from Markov's inequality.
\end{proof}

Given that our previously stated worst case for $\cost{D}$ is $\mathcal{O}(n^{3k+1})$, this tells us we are extremely unlikely to come across an example that achieves the worst case by examining random \v{C}ech or Vietoris--Rips complexes. 
In particular, the above result tells us that for the $k$-boundary matrix of \v{C}ech and Vietoris--Rips filtrations (i.e., in homology degree $k-1$), $\P(\# D' \ge n^{k+\eps}) \to 0$ and $\P(\cost{D} \ge n^{2k+1+\eps}) \to 0$.
Loosely speaking, this means that the larger the data set, the less likely we are to encounter the worst case during reduction.

\section{Discussion and conclusion}\label{sec_discussion}

In this paper, we presented two filtrations realizing the worst-case fill-in and complexity for barcode reduction, in homology and cohomology, of Vietoris--Rips filtrations in degree $1$. 
We remark that neither construction is in \emph{good order}, as defined in \cite{giunti_expected}. 
The results in \cite{giunti_expected} provide expected bounds on fill-in and complexity for Vietoris--Rips filtrations in good order that are much lower than the worst cases, thus suggesting that filtrations in good order cannot achieve the theoretical worst case. 

\bibliography{bibliography}

\appendix

\section{Probabilistic bound for Erd\H{o}s--R\'enyi filtrations}\label{sec_er_bounds}

We adapt the results of \cite{giunti_expected} to obtain bounds similar to the ones in \cref{vr_cech_bounds} also for the case of Erd\H{o}s--R\'enyi filtrations.
\medskip

We fix n points and pick a value in $[0,1]$ uniformly at random for each possible edge. The \define{random Erd\H{o}s--R\'enyi complex at scale} $\alpha$, denoted $\mathrm{ER}(n,\alpha)$, is the largest subcomplex of the full simplicial complex on $n$ vertices that contains all edges of length at most $\alpha$. 
We obtain the \define{Erd\H{o}s--R\'enyi filtration model} $\mathrm{ER}(n)$ by letting the scale $\alpha$ range from $0$ to $1$. 

The authors of \cite{giunti_expected} show that if $D'$ is the reduced $k$-boundary matrix of the Erd\H{o}s--R\'enyi filtration $\mathrm{ER}(n)$, then 
\[
\mathbb{E}(\# D')=\mathcal{O}(n^3\log n), \qquad \text{ and } \qquad
\cost{D}=\mathcal{O}(n^6 \log n) \, .
\]
These expected bounds allow us to find probabilistic results for the fill-in and costs of Erd\H{o}s--R\'enyi filtrations.

\begin{corollary}
    Let $D$ be the 1-boundary matrix of an Erd\H{o}s--R\'enyi filtration. Then for all $\eps > 0$,
    \[
        \lim_{n \to \infty} \P(\# D' \ge n^{3 + \eps}) = 0,
    \]
    and
    \[
        \lim_{n \to \infty} \P(\cost D \ge n^{6 + \eps}) = 0.
    \]
\end{corollary}

\begin{proof}
    This follows from the bounds in \cite[Section 6]{giunti_expected} and arguments similar to the ones in \cref{vr_cech_bounds}. 
\end{proof}

\end{document}